\pdfoutput=1
\documentclass[reqno]{amsart}

\usepackage{amsfonts}
\usepackage{amsmath}
\usepackage{amssymb}
\usepackage{mathtools}
\usepackage{enumitem}
\usepackage{xcolor}
\usepackage{graphicx}
\usepackage{bm}
\usepackage[square,numbers,sort&compress]{natbib}

\usepackage{hyperref}
\hypersetup{colorlinks=true,linkcolor=blue,citecolor=red}
\allowdisplaybreaks[2]
\hypersetup{pdftitle={Sharp regularity of p-harmonic functions near p = 2},
 pdfauthor={Jehan Oh},pdfsubject={Nonlinear elliptic equations and regularity}}
\newtheorem{theorem}{Theorem}[section]
\newtheorem{lemma}[theorem]{Lemma}
\newtheorem{corollary}[theorem]{Corollary}
\newtheorem{proposition}[theorem]{Proposition}

\theoremstyle{definition}

\numberwithin{equation}{section}

\newcommand{\dist}{\operatorname{dist}}
\newcommand{\supp}{\operatorname{supp}}
\newcommand{\loc}{\operatorname{loc}}

\renewcommand{\div}{\operatorname{div}}

\newcommand{\Sym}{\operatorname{Sym}_0(n)}
\newcommand{\cone}{\mathcal C}

\newcommand{\diag}{\operatorname{diag}}

\newcommand{\dd}{\mathrm{d}}

\newcommand{\ex}{\mathcal E_p}
\begin{document}

\title[Sharp regularity of $p$-harmonic functions near $p=2$]{Sharp regularity of\\ $p$-harmonic functions near $p=2$}

\author{Jehan Oh}\address{Department of Mathematics, Kyungpook National University, Daegu, 41566, Republic of Korea} \email{jehan.oh@knu.ac.kr}

\subjclass[2020]{Primary 35J92; Secondary 35B65, 35J70}
\date{December 10, 2026. Revised December 23, 2026.}
\keywords{$p$-harmonic functions, optimal gradient regularity, critical points, homogeneous solutions, natural gradient, excess decay}

\begin{abstract}
For $2<p<2+d_*$, where $d_*>0$ is independent of the dimension, we prove the sharp $C^{1,\gamma(p)}$ estimate for scalar $p$-harmonic functions in every dimension $n\geq2$. The exponent is the optimal planar exponent, and the constant in the estimate depends only on $n$. For $n\geq3$, the rescalings of order $1+\gamma$ centered at a critical point converge in $C^{1}$ and $W^{2,2}$ at the rate $O(r^{c(p-2)})$ with $c>0$ independent of $n$ and $p$. If the limit is not zero, then it depends on two variables, and near the critical point the critical set is contained in a $C^{1,1-\gamma}$ submanifold of codimension two. For the same range of $p$, we also prove the scalar case of the conjecture of Balci, Diening, and Weimar and determine the optimal regularity of the natural gradient. In the plane, we obtain an endpoint Hessian estimate for the corresponding conjugate exponents below two.
\end{abstract}
\maketitle

\section{\bf Introduction}\label{sec:intro}

Let $\Omega\subset\mathbb{R}^{n}$, $n\geq2$, be an open set, and let $p>2$ be fixed. This paper is concerned with real-valued weak solutions $h\in W^{1,p}_{\loc}(\Omega)$ of the $p$-Laplace equation
\begin{equation}\label{eq:pharm}
 \Delta_p h: =\div\big(|Dh|^{p-2}Dh\big)=0\quad\text{in }\Omega.
\end{equation}
Classical regularity theory yields $Dh\in C^{0,\alpha}_{\loc}(\Omega;\mathbb{R}^{n})$ for some $\alpha>0$ \cite{Ura68,Uhl77,Eva82,DiB83,Lew83,Tol84}. We ask whether solutions depending on two variables determine the optimal exponent in every dimension.

In the plane, Iwaniec and Manfredi \cite{IM89} identified the optimal exponent
\begin{equation}\label{eq:gamma}
 \gamma=\gamma(p): =\frac{p+\sqrt{p^{2}+12p-12}}{6(p-1)}.
\end{equation}
Extending a planar homogeneous solution of degree $1+\gamma$ by making it independent of the remaining variables gives the upper bound $\gamma$ in every dimension. We establish the matching estimate for a common range of $p$.

For a ball $B=B_r(x_0)\Subset\Omega$ and $1\leq s\leq p$, we write $\theta B=B_{\theta r}(x_0)$ for $\theta>0$ and set
\[
 (f)_B=\frac{1}{|B|}\int_B f\,\dd x\qquad\text{and}\qquad
 M_s(h;B)=\big((|Dh|^{s})_B\big)^{\frac1s}.
\]
We denote by $\alpha_n(p)$ the supremum of all $\alpha\in(0,1)$ such that the estimate
\[
 r^{\alpha}[Dh]_{C^{0,\alpha}(\frac12B)}\leq C M_p(h;B)
\]
holds for every solution of \eqref{eq:pharm} on every interior ball, where $C$ depends only on $n$, $p$, and $\alpha$. In our main result, this estimate is proved for $\alpha=\gamma$.

\begin{theorem}\label{thm}
There exists an absolute constant $d_*>0$ with the following property. Let $n\geq2$ and $2<p<2+d_*$, and let $h$ be a weak solution of \eqref{eq:pharm}. Then
\begin{equation}\label{main}
 r^{\gamma}[Dh]_{C^{0,\gamma}(\frac12B)}
 \leq K_n M_2(h;B)\leq K_n M_p(h;B)
\end{equation}
for every ball $B=B_r(x_0)\Subset\Omega$, where the constant $K_n$ depends only on $n$. Moreover, there exists a nonconstant entire $p$-harmonic function $U$ in $\mathbb{R}^{n}$ satisfying $DU\notin C^{0,\alpha}(B_1)$ for every $\gamma<\alpha\leq 1$. Consequently,
\[
                  \alpha_n(p)=\alpha_2(p)=\gamma(p).
\]
\end{theorem}

Iwaniec and Manfredi \cite{IM89} proved planar $C^{1,\gamma}$ regularity by a hodograph transformation near critical points. Sobral, Teixeira, and Urbano \cite{STU26} obtained quantitative estimates for every $\alpha<\gamma$. Estimates of Baernstein and Kovalev \cite{BK05} for exponents above $1/(p-1)$ were central to the planar $C^{p'}$-regularity proof of Ara\'ujo, Teixeira, and Urbano \cite{ATU17}, where $p'=p/(p-1)$.

In higher dimensions, Pimentel, Rampasso, and Santos \cite{PRS20} established estimates for each fixed $\alpha<1$ and all $p>2$ sufficiently close to $2$. The admissible range depends on $n$ and $\alpha$. Lee and Lee \cite[Theorem~1.3 and Corollary~1.4]{LL26} proved an interior estimate with exponent
\[
              \frac{1}{p-1}+c(p-2)
\]
for each fixed $0<c<1/2$ and $p>2$ sufficiently close to $2$. The range depends on $n$ and $c$, and the constant on $n$, $p$, and $c$. They determined the first-order asymptotics of $\alpha_n(p)$ and proved $C^{p'}$ regularity near $2$ for bounded right-hand sides. We refer to \cite{ATU17,ATU18} for the reduction to the homogeneous equation and to Ma, Wang, and Zhu \cite{MWZ26} for large $p$. Theorem~\ref{thm} determines $\alpha_n(p)$ exactly for $2<p<2+d_*$.

The $C^{p'}$-regularity conjecture asserts local $C^{1,1/(p-1)}$ regularity for weak solutions of the $p$-Poisson equation with bounded right-hand side. After the first version of this paper appeared, T.~Lee and the author \cite{LO26} proved it for all $n\geq2$ and $p>2$ with computer assistance. An independent proof is presented in the concurrent preprint \cite{Hexagon}. For the range of $p$ in Theorem~\ref{thm}, which does not depend on the dimension, we obtain a direct proof without computer assistance. By the reduction of Ara\'ujo, Teixeira, and Urbano \cite[Theorem~2]{ATU18}, it is enough to have an interior $C^{1,\alpha}$ estimate for $p$-harmonic functions with some $\alpha>1/(p-1)$, and Theorem~\ref{thm} provides such an estimate with $\alpha=\gamma(p)$. The inequality $\gamma(p)>1/(p-1)$ holds for every $p>2$, because $\gamma$ is the unique positive root of the polynomial $H_p(t)=3(p-1)t^{2}-pt-1$ and $H_p$ takes the value $-2(p-2)/(p-1)<0$ at $t=1/(p-1)$.

\begin{corollary}\label{cor:cpprime}
Let $n\geq2$ and $2<p<2+d_*$. Every weak solution $u\in W^{1,p}(B_1)$ of
\[
 -\Delta_pu=f\in L^{\infty}(B_1)\quad\text{in }B_1\subset\mathbb{R}^{n}
\]
belongs to $C^{1,\frac{1}{p-1}}_{\loc}(B_1)$ and satisfies
\[
 \|u\|_{C^{1,\frac{1}{p-1}}(B_{1/2})}
 \leq C\Bigl(\|u\|_{L^{p}(B_1)}+\|f\|_{L^{\infty}(B_1)}^{\frac{1}{p-1}}\Bigr),
\]
where $C$ depends only on $n$ and $p$.
\end{corollary}

We next describe the behavior of a solution $h$ near a critical point $x_0$, that is, a point where $Dh(x_0)=0$. In accordance with the sharp exponent $\gamma$, we set
\[
 k=1+\gamma,\qquad h_{x_0,r}(x)=\frac{h(x_0+rx)-h(x_0)}{r^{k}}.
\]
It follows from $Dh(x_0)=0$ and \eqref{main} that the rescalings $h_{x_0,r}$ are locally precompact in $C^{1}$ as $r\to0$, so that every sequence of radii tending to zero has a subsequence along which the rescalings converge. In the following theorem we show that, for $n\geq3$, the whole family converges, and we describe the limit and the rate of convergence.

\begin{theorem}\label{thm:tangent}
Let $n\geq3$ and $2<p<2+d_*$, and let $h$ be a weak solution of \eqref{eq:pharm} with $Dh(x_0)=0$. Then there exists a unique function $U$ such that
\[
 h_{x_0,r}\longrightarrow U\quad\text{in }W^{2,2}_{\loc}(\mathbb{R}^{n})\cap C^{1,\alpha}_{\loc}(\mathbb{R}^{n})
 \quad\text{as }r\to0,\qquad 0<\alpha<\gamma .
\]
Either $U=0$ or $U$ is an entire $k$-homogeneous $p$-harmonic function depending on only two variables after an orthogonal change of coordinates.

For some absolute constant $c>0$ and $\nu=c(p-2)$, we have
\begin{equation}\label{eq:tangent}
 \|h_{x_0,r}-U\|_{C^{1}(B_1)}+\|h_{x_0,r}-U\|_{W^{2,2}(B_2)}
 \leq K_n s^{-\gamma}M_2(h;B_s(x_0))\Bigl(\frac rs\Bigr)^{\nu}
\end{equation}
for every $B_s(x_0)\Subset\Omega$ and $0<r\leq s/8$. The constant $K_n$ depends only on $n$. If $U\ne0$, then for all sufficiently small $r>0$,
\begin{equation}\label{eq:tangent-fast}
 \|h_{x_0,r}-U\|_{C^{1}(B_1)}+\|h_{x_0,r}-U\|_{W^{2,2}(B_2)}
 \leq K_{h,x_0,n,p}\,r^{1-\gamma}.
\end{equation}
In the case $U=0$, we have
\begin{equation}\label{eq:tangent-zero}
 \sup_{B_r(x_0)}|Dh|
 \leq K_n M_2(h;B_s(x_0))\Bigl(\frac rs\Bigr)^{\gamma+\nu},
 \qquad 0<r\leq s/8 .
\end{equation}
\end{theorem}

For each critical point $x$, let $U^{x}$ be the limit given by Theorem~\ref{thm:tangent}, and define
\[
 Z=\{x\in\Omega:Dh(x)=0\},\qquad Z_*=\{x\in Z:U^{x}\ne0\}.
\]
To the best of our knowledge, no a priori bound on the Hausdorff dimension of the critical set of a $p$-harmonic function is known for $n\geq3$ and $p\ne2$; see \cite[Section~1]{AMMO25}. By comparing the rescalings at two nearby critical points, we shall derive the following result on $Z_*$ from \eqref{eq:tangent} and \eqref{eq:tangent-fast}.

\begin{theorem}\label{thm:critical-set}
Let $n\geq3$ and $2<p<2+d_*$, and let $h$ be a solution of \eqref{eq:pharm}. Then $Z_*$ is relatively open in $Z$, and for every $x\in Z_*$ there is a neighborhood $V$ of $x$ such that $Z\cap V$ is contained in a $C^{1,1-\gamma}$ submanifold of codimension two. In particular, we have
\[
 \dim_{\mathcal H}Z_*\leq n-2 .
\]
\end{theorem}

Note that the dimension bound concerns $Z_*$ and not the whole set $Z$. At the points of $Z\setminus Z_*$, on the other hand, \eqref{eq:tangent-zero} improves the decay of the gradient in Theorem~\ref{thm} by the factor $(r/s)^{\nu}$.

Our approach is to subtract from $h$ its affine part at the center and to project the localized dilates onto the trace-free quadratics with respect to the Gaussian measure. Averaging these projections over a fixed interval of logarithmic scales, we obtain a matrix $A(t)$, where $t=\log r$. This matrix is compared with the cone $\cone$ of trace-free symmetric matrices of rank at most two, whose nonzero elements are given by the equality cases for the first variation in the work of Lee and Lee \cite[Proposition~A.2]{LL26}. We put $R=(\lambda_{\max}(A)-\lambda_{\min}(A))/\sqrt2$ and $D=\dist(A,\cone)$. By averaging over the polar angle in the plane of two extreme eigenvectors, we show that the inner product $L:\Phi(A)$ defined in Section~\ref{sec:profiles} is bounded from below by $cR\min\{1,D^{2}/R^{2}\}$. This lower bound will be used when $A(t)$ is away from $\cone$. If $A(t)$ is close to $\cone$, then we subtract the planar profile associated with a nearest point of the cone. One of the resulting error terms is singular on the axis, but it changes sign under a quarter-turn in the plane of the profile, and for this reason only the trace-free planar part of a quadratic test function contributes to its projection. As this part vanishes to second order on the axis, the projected error for the perturbed profile turns out to be of order $D^{2}/R$. In this way, we arrive at the two differential inequalities stated in Proposition~\ref{prop:projection-comparison}.

We remark that the rate in \eqref{eq:tangent} is the same for both norms and independent of the dimension. To see why such a rate is difficult to obtain for the gradient, let us write a nonzero profile in the form $U=\rho^{1+\gamma}f(\theta)$ with $\rho=(x_1^{2}+x_2^{2})^{1/2}$, and let $\delta=1-\gamma$. Then $|\partial_{\rho\rho}U|$ is comparable to $\rho^{-\delta}$ in every sector on which $|f|$ is bounded away from zero. The integral $\int_0^{1}\rho^{1-2n\delta}\,\dd\rho$ is infinite if $n\delta\geq1$, and in this case $D^{2}U$ does not belong to $L^{2n}_{\loc}$. Consequently, if we applied Morrey's inequality directly with the exponent $2n$, we would have to restrict $p$ to a range shrinking as $n$ increases. We therefore work with Gaussian estimates for the fixed exponents $3/2$ and $2$, and the gradient is estimated by taking averages over small balls and using, in the two transverse variables, a Hardy inequality whose pole depends on the center of the ball.

If the limit is nonzero, then the error in \eqref{eq:tangent-fast} is of order $r^{2}$ before rescaling. To reach this order, we must eliminate from the evolution equation of $A(t)$ an error term that is linear in $D$. To do so, we add to the planar profile a solution of the equation linearized at this profile, chosen in such a way that its quadratic projection equals the difference between $A(t)$ and the nearest point of $\cone$. For the rate in $W^{2,2}$, we also have to treat a thin cylinder around the axis $\{\rho=0\}$ separately, since $D^{2}U$ is unbounded there.

The rescalings converge in the planar case as well. For $n=2$, the rate is $(r/s)^{3/4}$ in $W^{2,3/2}(B_2)$ and $(r/s)^{1/2}$ in both $W^{2,2}(B_2)$ and $C^{1}(B_1)$, with the same prefactor and the same range of $r$ as in \eqref{eq:tangent}, and the exponent in \eqref{eq:tangent-zero} is replaced by $\gamma+3/4$. We shall prove this in Section~\ref{sec:proof}, after the proof of Theorem~\ref{thm:tangent}.

Applying \eqref{eq:tangent} on arbitrarily large balls, we obtain the following classification.

\begin{corollary}\label{cor:global}
Let $n\geq3$ and $2<p<2+d_*$, and let $c$ denote the absolute constant from Theorem~\ref{thm:tangent}. Assume that $h$ is a $p$-harmonic function in $\mathbb{R}^{n}$ satisfying $Dh(x_0)=0$ and
\[
 \sup_{B_s(x_0)}|h-h(x_0)|=o\!\left(s^{1+\gamma+c(p-2)}\right)
                 \qquad\text{as }s\to\infty .
\]
Then we have $h(x_0+x)=h(x_0)+U(x)$ for every $x\in\mathbb{R}^{n}$, where $U$ is the limit given by Theorem~\ref{thm:tangent}. Every nonconstant solution of this type is, after a rotation, a function of two variables. In particular, the above conclusion holds whenever $\sup_{B_s(x_0)}|h-h(x_0)|=O(s^{1+\gamma})$.
\end{corollary}

Theorem~\ref{thm} also yields a Liouville property in every dimension $n\geq2$ without any assumption on the critical set. Kilpel\"ainen, Shahgholian, and Zhong \cite[Section~2]{KSZ07} showed by a blow-up argument that, given a $C^{1,\alpha}$ estimate for $p$-harmonic functions, every entire solution growing slower than $|x|^{1+\alpha}$ is affine. In the planar case, they obtained the growth rate $1+\gamma$ for every $p>2$. For $2<p<2+d_*$, we have the same rate in every dimension, which means that a $p$-harmonic function $h$ in $\mathbb{R}^{n}$ is affine whenever $\sup_{B_s}|h|=o(s^{1+\gamma})$ as $s\to\infty$. Indeed, by \eqref{main} and Caccioppoli's inequality, we have
\[
 [Dh]_{C^{0,\gamma}(B_{s/2})}\leq K_ns^{-\gamma}M_p(h;B_s)
 \leq \frac{C}{s^{1+\gamma}}\sup_{B_{2s}}|h|
\]
where $C$ depends only on $n$ and $p$, and the right-hand side tends to zero as $s\to\infty$. The planar profiles of degree $1+\gamma$ show that $o(s^{1+\gamma})$ cannot be replaced by $O(s^{1+\gamma})$ here.

We now turn to the natural gradient
\[
        F=V_p(Dh)\qquad\text{with}\qquad V_p(z)=|z|^{\frac{p-2}{2}}z.
\]
Note that $|F|^{2}=|Dh|^{p}$. The excess of $h$ on a ball $B$ is defined to be the $L^{2}$ mean oscillation of $F$, that is,
\[
 \ex(h;B)=\left(\frac{1}{|B|}\int_B|F-(F)_B|^{2}\,\dd x\right)^{\frac12}.
\]
The excess vanishes precisely when $h$ is affine on $B$. For $p$-harmonic maps of arbitrary target dimension and $1<p<\infty$, Balci, Diening, and Weimar \cite[Conjecture~2.28]{BDW20} conjectured that $F$ is $C^{1}$ and $\ex(h;\theta B)\leq C\theta\ex(h;B)$ for $0<\theta\leq1$. In dimensions $n\geq3$, Balci, Behn, Diening, and Storn \cite{BBDS26} constructed vector-valued counterexamples to $C^{1}$ regularity for $1<p<2$. Kauranen and Siltakoski \cite[Corollary~1.2]{KS26} disproved both assertions for scalar solutions in dimensions $n\geq3$ and for $p<2$ close to $2$.

For $p>2$, the conjecture of Balci, Diening, and Weimar implies the $C^{p'}$-regularity conjecture, as noted after \cite[Conjecture~2.28]{BDW20}. Indeed, extending $V_p^{-1}(w)=|w|^{2/p-1}w$ by zero at the origin gives a globally $2/p$-H\"older continuous map. For scalar solutions, linear decay on all subballs of $B=B_r(x_0)$ and Campanato's characterization of Lipschitz continuity yield
\[
 r^{\frac2p}[Dh]_{C^{0,\frac2p}(\frac12B)}
 \leq C\big(r[F]_{C^{0,1}(\frac12B)}\big)^{\frac2p}
 \leq C\ex(h;B)^{\frac2p}\leq C M_p(h;B).
\]
Since $2/p-1/(p-1)=(p-2)/(p(p-1))>0$, we can use Caccioppoli's inequality and the reduction theorem of Ara\'ujo, Teixeira, and Urbano \cite[Theorem~2]{ATU18} to obtain $C^{p'}$ regularity for the scalar $p$-Poisson equation with bounded right-hand side.

For the exponent of Lee and Lee \cite[Theorem~1.3]{LL26} with an arbitrary fixed $0<c<1/2$, we have
\[
 \frac{2}{p}-\left(\frac{1}{p-1}+c(p-2)\right)
 =(p-2)\left(\frac{1}{p(p-1)}-c\right)>0
\]
if $p>2$ is sufficiently close to $2$, depending on $c$. Thus it cannot be decided from the first-order asymptotics alone whether $\alpha_n(p)>2/p$.

The role of the exponent $2/p$ becomes apparent at a critical point $x_0$. Indeed, the bound $|Dh(x)|\leq C|x-x_0|^{\alpha}$ near $x_0$ implies that $|F(x)|\leq C^{p/2}|x-x_0|^{p\alpha/2}$, and therefore $DF(x_0)=0$ whenever $\alpha>2/p$. This condition is satisfied by $\gamma(p)$, even though $\gamma(p)$ and $2/p$ agree to first order at $p=2$. To verify that $\gamma(p)>2/p$, we return to the polynomial $H_p$ and observe that
\[
 H_p(\gamma)=0\qquad\text{and}\qquad H_p\Bigl(\frac2p\Bigr)=-\frac{3(p-2)^{2}}{p^{2}}<0.
\]
This gives $\gamma>2/p$, and consequently the number
\[
 \beta=\beta(p): =\frac p2\gamma(p)-1
\]
is positive. Throughout the paper, we assume that $d_*\leq1/4$. As $\gamma(p)<1$, it follows that $0<\beta(p)<1$ for every $2<p<2+d_*$.

For these $p$, let $\beta_n(p)$ be defined in analogy with $\alpha_n(p)$ as the supremum of all $\sigma\in(0,1)$ such that
\[
 r\|DF\|_{L^{\infty}(\frac12B)}+r^{1+\sigma}[DF]_{C^{0,\sigma}(\frac12B)}
 \leq C M_p(h;B)^{\frac p2}
\]
holds with a constant $C=C(n,p,\sigma)$ for every solution and every ball as above. In the next theorem we show that $\beta_n(p)=\beta(p)$ and that the estimate is also true for the endpoint $\sigma=\beta(p)$, even with the excess of $h$ on the right-hand side.

\begin{theorem}\label{thm:natural}
Let $n\geq2$ and $2<p<2+d_*$, and let $h$ be a weak solution of \eqref{eq:pharm}. Then $F=V_p(Dh)$ belongs to $C^{1,\beta}_{\loc}(\Omega;\mathbb{R}^{n})$, and $DF=0$ on the set $\{Dh=0\}$. Moreover, for every ball $B=B_r(x_0)\Subset\Omega$, we have
\begin{equation}\label{eq:relative}
 r\|DF\|_{L^{\infty}(\frac12B)}+r^{1+\beta}[DF]_{C^{0,\beta}(\frac12B)}
 \leq K_n\ex(h;B).
\end{equation}
The exponent is optimal. More precisely,
\[
            \beta_n(p)=\frac p2\alpha_n(p)-1=\beta(p).
\]
\end{theorem}

As a consequence of Theorem~\ref{thm:natural}, the excess decays at least linearly on concentric balls. If the center is a critical point of $h$, then the power improves to $1+\beta$.

\begin{theorem}\label{thm:excess}
Under the assumptions of Theorem~\ref{thm:natural}, for every $B=B_r(x_0)\Subset\Omega$ and $0<\theta\leq1$, we have
\begin{equation}\label{eq:linear}
             \ex(h;\theta B)\leq K_n\theta\ex(h;B).
\end{equation}
If $Dh(x_0)=0$, then
\begin{equation}\label{eq:critical}
 \ex(h;\theta B)\leq M_p(h;\theta B)^{\frac p2}
       \leq K_n\theta^{1+\beta}\ex(h;B).
\end{equation}
The powers $1$ and $1+\beta$ in \eqref{eq:linear} and \eqref{eq:critical}, respectively, are sharp.
\end{theorem}

Theorems~\ref{thm:natural} and \ref{thm:excess} together prove \cite[Conjecture~2.28]{BDW20} for scalar solutions and $2<p<2+d_*$. Estimate \eqref{eq:relative} is much stronger than the corresponding estimate with $M_p(h;B)^{p/2}$ on the right-hand side when $Dh$ is close to a nonzero constant, because the excess may then be arbitrarily small compared to $M_p(h;B)^{p/2}$. The explicit formula for $\gamma(p)$ also yields the expansions of both optimal exponents at $p=2$.

\begin{corollary}\label{cor:asympt}
As $d\searrow0$, uniformly for $n\geq2$,
\begin{align*}
 \alpha_n(2+d)&=1-\frac12d+\frac7{16}d^{2}+O(d^{3}),\\
 \beta_n(2+d)&=\frac3{16}d^{2}+O(d^{3}).
\end{align*}
\end{corollary}

In Corollary~\ref{cor:other}, we combine the same estimate for the natural gradient with the planar bounds of Sobral, Teixeira, and Urbano \cite{STU26} and the large-$p$ bounds of Ma, Wang, and Zhu \cite{MWZ26}.

For $1<q<2$, Iwaniec and Manfredi \cite{IM89} identified the optimal regularity order of planar $q$-harmonic functions as
\begin{equation}\label{eq:order}
 s(q)=\frac16\left(7+\frac1{q-1}
          +\sqrt{1+\frac{14}{q-1}+\frac1{(q-1)^{2}}}\right).
\end{equation}
For $j\geq2$, $0<\alpha<1$, and $j+\alpha<s(q)$, Manfredi, Sobral, Teixeira, and Urbano \cite[Theorem~1.1]{MSTU26} bounded the interior $C^{j,\alpha}$ norm by the $L^{q}$ norm of the solution. The next theorem answers their endpoint question \cite[Remark~1.2(i)]{MSTU26} for all $q<2$ sufficiently close to $2$, and for such $q$ we have $2<s(q)<3$.

\begin{theorem}\label{thm:dual}
Let $\varepsilon_*=d_*/(1+d_*)$. Then there is an absolute constant $K<\infty$ such that, whenever $2-\varepsilon_*<q<2$ and $v\in W^{1,q}_{\loc}(B_1)\cap L^{q}(B_1)$ is a scalar $q$-harmonic function in the disk $B_1\subset\mathbb{R}^{2}$, we have
\begin{equation}\label{eq:dual}
 \sum_{j=0}^{2}\|D^{j}v\|_{L^{\infty}(B_{1/2})}
   +[D^{2}v]_{C^{0,\lambda}(B_{1/2})}\leq K\|v\|_{L^{q}(B_1)},
 \qquad \lambda=s(q)-2 .
\end{equation}
Here the constant $K$ is independent of $q$, and for each such $q$, the exponent $\lambda$ is optimal.
\end{theorem}

Theorem~\ref{thm:dual} will be derived from Theorem~\ref{thm} by a duality argument. For a $q$-harmonic function $v$ in a planar domain and $p=q/(q-1)$, the gradient $Dv$ is locally a rotation of the flux $|Dh|^{p-2}Dh$ of a $p$-harmonic function $h$. The optimal exponents correspond to each other under this identification, since by \eqref{eq:gamma} and \eqref{eq:order} we have
\[
             s(q)=1+(p-1)\gamma(p).
\]
Any loss in the exponent for $Dh$ would thus be inherited by the estimate for $D^{2}v$, and this is the reason why we need the endpoint exponent for $Dh$. Both the flux and $V_p(Dh)$ will be treated in Section~\ref{sec:natural} by a single estimate for powers of the gradient. By the same conjugacy, $V_p(Dh)$ can be identified with a rotation of $V_q(Dv)$. In Corollary~\ref{cor:planar-dual}, we transfer the natural gradient estimates to planar $q$-harmonic functions for $1<q<2$. For scalar planar solutions and every $1<p<\infty$, the $C^{1}$ regularity of the natural gradient follows from the results of Iwaniec and Manfredi \cite{IM89}, as observed in \cite{BBDS26,KS26}. What we add in Corollaries~\ref{cor:other}\textup{(i)} and \ref{cor:planar-dual} is the bound of $DF$ by the excess and the linear decay of the excess. Since the case of the exponent $2$ is classical, it follows that both assertions of \cite[Conjecture~2.28]{BDW20} hold for scalar planar solutions and every exponent in $(1,\infty)$.

The remainder of this paper is organized as follows. In Section~\ref{sec:profiles}, we introduce the Gaussian projection and the cone $\cone$, construct planar profiles with bounds that are uniform as $p\searrow2$, and prove a dimension-independent lower bound for the first variation in terms of the distance to $\cone$. Section~\ref{sec:balls} is devoted to a Hessian estimate and a weighted inverse estimate, from which we derive two differential inequalities for the Gaussian projection of the rescaled solution. In Section~\ref{sec:proof}, we integrate these inequalities to prove Theorem~\ref{thm} and Corollary~\ref{cor:cpprime}. We then linearize the equation at a planar profile to prove Theorem~\ref{thm:tangent}, and obtain Theorem~\ref{thm:critical-set} and Corollary~\ref{cor:global} from it. Finally, in Section~\ref{sec:natural}, we estimate powers of the gradient. In this way, we prove Theorems~\ref{thm:natural} and \ref{thm:excess} and Corollaries~\ref{cor:asympt} and \ref{cor:other}, and then use planar duality for Theorem~\ref{thm:dual} and Corollary~\ref{cor:planar-dual}.

\section{\bf Planar solutions and a matrix inequality}\label{sec:profiles}

Throughout Sections~\ref{sec:profiles}--\ref{sec:proof}, we write
\[
 d=p-2,\qquad k=1+\gamma,\qquad \delta=1-\gamma .
\]
By \eqref{eq:gamma}, $3(p-1)\gamma^{2}-p\gamma-1=0$ and $\delta=d/2+O(d^{2})$. We assume $0<d<d_*\leq1/4$. Since $\gamma$ is decreasing in $p$ and $\gamma(9/4)>7/8$, this gives $0<\delta<1/8$. All further restrictions on $d_*$ are numerical. We write $K$ for an absolute constant, $K_q$ for one depending only on $q$, and $K_n$ for one depending only on $n$. These constants may vary from line to line.

Let $\Sym$ denote the space of real symmetric trace-free $n\times n$ matrices. For symmetric matrices $A$ and $M$, we write $A:M=\operatorname{tr}(AM)$ and $|A|=(A:A)^{1/2}$. Unless a subscript indicates otherwise, matrix norms are Hilbert--Schmidt norms. We denote by $G$ a standard Gaussian vector in $\mathbb{R}^{n}$ and by $\dd\mathsf g_n(y)=(2\pi)^{-n/2}e^{-|y|^{2}/2}\,\dd y$ its law. If $f$ is an integrable function with finite quadratic moments, we define
\[
 \mathcal Q f=\operatorname{tf}\mathbb E[(G\otimes G-I)f(G)]
 \qquad\text{and}\qquad P_A(y)=\frac12 y^{\mathsf T}Ay ,
\]
where $\operatorname{tf}M=M-(\operatorname{tr}M)I/n$ stands for the trace-free part of $M$. The matrix $\mathcal Qf$ will be called the quadratic projection of $f$. With this normalization, we have $\mathcal QP_A=A$ for every $A\in\Sym$. For $1<q<\infty$, the conjugate exponent is denoted by $q'=q/(q-1)$. For every symmetric matrix $M$, we have, with constants independent of the dimension,
\begin{equation}\label{eq:gu-quadratic-test}
 \|G^{\mathsf T}MG-\operatorname{tr}M\|_{L^{q'}(\mathsf g_n)}
 \leq K_q|M|\qquad\text{and}\qquad
 |\mathcal Q f|\leq K_q\|f\|_{L^{q}(\mathsf g_n)} .
\end{equation}
Indeed, the square of the $L^{2}$ norm of the centered quadratic form in the first bound is $2|M|^{2}$. As $\mathsf g_n$ is a probability measure, this proves the first bound for $q'\leq2$, while for $q'>2$ it follows from Gaussian hypercontractivity. For the second bound, it is then enough to test $\mathcal Qf$ against trace-free matrices of unit norm and to use H\"older's inequality.

By $\cone$ we denote the cone of all matrices that are orthogonally conjugate to $\diag(\lambda,-\lambda,0,\ldots,0)$ for some $\lambda\in\mathbb{R}$. We shall need an explicit expression for the distance from a matrix $A\in\Sym\setminus\{0\}$ to $\cone$. Let $\lambda_+$ be the largest and $\lambda_-$ the smallest eigenvalue of $A$, choose corresponding unit eigenvectors $e_+$ and $e_-$, and define
\begin{equation}\label{eq:guniv-cone}
 \begin{gathered}
 R=\frac{\lambda_+-\lambda_-}{\sqrt2},\qquad
 L=\frac{e_+\otimes e_+-e_-\otimes e_-}{\sqrt2},\\
 C=RL,\qquad E=A-C,\qquad D=|E|.
 \end{gathered}
\end{equation}
Then $C$ has minimal distance to $A$ among all points of $\cone$, and $D=\dist(A,\cone)$. Indeed, every element of $\cone$ can be written as $tL$ with $t\geq0$, where $L$ is now built from an arbitrary orthonormal pair, and we compute $|A-tL|^{2}=|A|^{2}-2t(A:L)+t^{2}$. The maximal value of $A:L$ among all these $L$ is $R$, and only pairs of extreme eigenvectors attain it. Minimizing $|A-tL|^{2}$ over all $t\geq0$ and all such $L$, we therefore obtain the minimum $|A|^{2}-R^{2}$, and every nearest point in $\cone$ is of the form \eqref{eq:guniv-cone}. In the splitting $\operatorname{im}C\oplus\ker C$, we have
\[
 E=\lambda_0 I_2\oplus B_0,\qquad
 \lambda_0=\frac{\lambda_++\lambda_-}{2},\qquad E:L=0,\qquad D^{2}=|A|^{2}-R^{2}.
\]
Here $B_0$ is a symmetric matrix acting on $\ker C$. If $A=0$, then we put $C=E=0$ and $R=D=0$.

We now construct the planar solutions that will be used as comparison functions. Homogeneous $p$-harmonic functions in the plane were already studied by Aronsson \cite{Aro86}. Nevertheless, we include the construction for the degree $k$, since we need a special normalization and bounds that are uniform as $p\searrow2$.

\begin{lemma}\label{lem:guniv-planar}
There is an absolute constant $d_1>0$ with the following property. Suppose that $0<d=p-2<d_1$. Then for each $C\in\cone$ there exists an entire $k$-homogeneous $p$-harmonic function $U_C$ with $\mathcal Q U_C=C$, and for $C=0$ this function is $U_0=0$. If $C\ne0$, then $U_C(y)$ depends only on the projection $y'$ of $y$ onto $\operatorname{im}C$. In addition, setting $\rho=|y'|$ and denoting by $J$ the rotation by $\pi/2$ in $\operatorname{im}C$, extended by the identity on $\ker C$, we have
\begin{equation}\label{eq:guniv-planar}
 \begin{gathered}
 U_C(Jy)=-U_C(y),\qquad |D^{2}U_C(y)|\leq K|C|\rho^{-\delta},\\
 c|C|\rho^{\gamma}\leq |DU_C(y)|\leq K|C|\rho^{\gamma} \qquad(\rho>0),
 \end{gathered}
\end{equation}
with numerical constants $c,K>0$. Finally, we have $U_C\in W^{2,q}_{\loc}(\mathbb{R}^{n})$ for all $q\geq1$ satisfying $q\delta<2$.
\end{lemma}

\begin{proof}
We introduce polar coordinates $(\rho,\theta)$ in the plane and look for a solution of the form $U=\rho^{k} f(\theta)$. If we set $b_p=1+(p-1)\gamma$ and $g=k^{2} f^{2}+(f')^{2}$, then the equation for $U$ reduces to
\[
 (g^{\frac d2}f')'+kb_p g^{\frac d2}f=0,\qquad f(0)=1,\qquad f'(0)=0 .
\]
The solution for $p=2$ is $\cos(2\theta)$. Where $g>0$, the coefficient of $f''$ after division by $g^{d/2}$ is $1+d(f')^{2}/g\geq1$, and so the equation can be solved for $f''$. By the continuous dependence of solutions on the parameter throughout $[0,2\pi]$, we have $f\to\cos(2\theta)$ in $C^{2}$ as $d\searrow0$, and $g$ is uniformly bounded from above and away from zero. We claim that $\pi/4$ is the first positive zero of $f$. Setting $v=-f'/(kf)$ up to this zero, we obtain
\[
 \frac{\dd\theta}{\dd v}
 =\frac{1}{1+v^{2}}+\frac{1-b_p}{b_p+(p-1)kv^{2}}.
\]
Since $v=\infty$ at the first zero, the corresponding angle is found by integrating the right-hand side over $(0,\infty)$, and it is equal to
\[
 \frac\pi2\biggl(1-\frac{b_p-1}{\sqrt{(p-1)kb_p}}\biggr).
\]
This is equal to $\pi/4$ if and only if $4(b_p-1)^{2}=(p-1)kb_p$. In view of the identities $b_p-1=(p-1)\gamma$ and $kb_p=1+p\gamma+(p-1)\gamma^{2}$, the latter condition reduces to $3(p-1)\gamma^{2}-p\gamma-1=0$, which is satisfied by the choice of $\gamma$. Reflecting $f$ evenly about $0$ and oddly about $\pi/4$, we see by uniqueness that $f(-\theta)=f(\theta)$ and $f(\theta+\pi/2)=-f(\theta)$. Then \eqref{eq:guniv-planar} follows, up to normalization, by differentiation in polar coordinates. On compact cylinders, the flux across $\rho=\varepsilon$ is $O(\varepsilon^{1+(p-1)\gamma})$, so that $U$ is a weak solution across the axis $\{\rho=0\}$. Moreover, $DU$ is continuous and the boundary terms on $\rho=\varepsilon$ are $O(\varepsilon^{1+\gamma})$, and hence the distributional Hessian of $U$ agrees with its pointwise Hessian. The bound on $D^{2}U$ then implies the $L^{q}_{\loc}$ integrability for $q\delta<2$.

The Gaussian coordinates are independent, and therefore the two symmetries imply that
\[
 \mathcal Q U=m_p\diag(1,-1,0,\ldots,0)\qquad\text{with}\qquad
 m_p=\frac12\mathbb E[(G_1^{2}-G_2^{2})U(G_1,G_2)] .
\]
The integral is two-dimensional and $U\to y_1^{2}-y_2^{2}$ as $d\searrow0$, and therefore $m_p\to2$ by dominated convergence. We can thus choose $d_1$ in such a way that $1\leq m_p\leq3$ for $d<d_1$. Now let $C\in\cone$ be nonzero. We choose coordinates in which the first and the second axis are spanned by unit eigenvectors of $C$ belonging to the positive and the negative eigenvalue, respectively, and in these coordinates we define $U_C$ as $U$ multiplied by $|C|/(\sqrt2\,m_p)$. Then $\mathcal QU_C=C$. The signs of the eigenvectors play no role, since $U$ is even in $y_1$ and in $y_2$.
\end{proof}

From now on, we assume that $d_*\leq d_1$. For $A\in\Sym$, we denote by $N_A$ the normalized infinity Laplacian of $P_A$, which is a homogeneous function of degree zero. Its quadratic projection determines the term of order $d$ in the evolution equation for the quadratic projection of the rescaled solution. More explicitly, we set
\[
 N_A(y)=\frac{y^{\mathsf T}A^{3}y}{y^{\mathsf T}A^{2}y}\quad(Ay\ne0),\qquad
 N_A(y)=0\quad(Ay=0),\qquad
 \Phi(A)=\frac12A-\mathcal Q N_A .
\]
In the following lemma, the component of $\Phi(A)$ in the direction of $L$ is estimated from below. If an extreme eigenvalue is multiple, then the estimate holds for every choice of the eigenvectors in \eqref{eq:guniv-cone}.

\begin{lemma}\label{lem:guniv-gap}
There exists a numerical constant $c>0$ such that, for all $n\geq2$, all $A\in\Sym\setminus\{0\}$, and every choice of $L$ in \eqref{eq:guniv-cone}, we have
\begin{equation}\label{eq:guniv-gap}
 L:\Phi(A)\geq cR\min\Bigl\{1,\frac{D^{2}}{R^{2}}\Bigr\}.
\end{equation}
\end{lemma}

\begin{proof}
As both sides of \eqref{eq:guniv-gap} are homogeneous of degree one in $A$, we may assume that $\lambda_+-\lambda_-=1$. The inequality is also unchanged if we replace $A$ by $-A$ and interchange the two chosen eigenvectors. We may therefore assume in addition that $\lambda_+\geq-\lambda_->0$. We work in an eigenbasis of $A$ whose first two vectors are $e_+,e_-$, and set
\[
 T=G_1^{2}+G_2^{2},\qquad Z_2=\sum_{j>2}\lambda_j^{2}G_j^{2},\qquad
 Z_3=\sum_{j>2}\lambda_j^{3}G_j^{2},\qquad
 X_\pm=\lambda_\pm^{2}T+Z_2.
\]
We first average over the polar angle $\theta$ of $(G_1,G_2)$, which is uniformly distributed when $T$ and the remaining coordinates are fixed. With $N_\pm=(\lambda_\pm^{3}T+Z_3)/X_\pm$, we have
\[
 N_A(G)=N_-+(N_+-N_-)\frac{X_+\cos^{2}\theta}
                         {X_+\cos^{2}\theta+X_-\sin^{2}\theta}.
\]
Let $F(\theta)$ denote the last fraction. By the substitution $x=\tan\theta$, the average of $F$ is $\sqrt{X_+}/(\sqrt{X_+}+\sqrt{X_-})$. To find the average of $F(\theta)\cos(2\theta)$, which we need below, we use the identity
\[
  (X_+-X_-)F(\theta)\cos^{2}\theta
    =X_+\cos^{2}\theta-X_-F(\theta).
\]
If $X_+\ne X_-$, we take the average on both sides and use $\cos(2\theta)=2\cos^{2}\theta-1$. The average of $F(\theta)\cos(2\theta)$ is then
\[
 \omega=\frac{\sqrt{X_+X_-}}{(\sqrt{X_+}+\sqrt{X_-})^{2}},
\]
and by continuity it equals $1/4$ if $X_+=X_-$.
By the definition of $\Phi$ and the identity $L:A=R$, we have $L:\Phi(A)=R/2-L:\mathcal QN_A$. Moreover, $L:\mathcal QN_A={\mathbb E[T\cos(2\theta)N_A(G)]/\sqrt2}={\mathbb E[T\omega(N_+-N_-)]/\sqrt2}$ since $L$ is trace-free and $\sqrt2\,L:(G\otimes G)=G_1^{2}-G_2^{2}=T\cos(2\theta)$. Using $R=1/\sqrt2$ and $\mathbb E T=2$, we obtain the identity
\[
 \frac{L:\Phi(A)}{R}=\mathbb E[T H]\qquad\text{with}\qquad
 H=\frac14-\omega(N_+-N_-).
\]

Since every eigenvalue lies in $[\lambda_-,\lambda_+]$, we have $\lambda_-Z_2\leq Z_3\leq\lambda_+Z_2$. Together with $X_-\leq X_+$ and $\lambda_+-\lambda_-=1$, this gives
\[
 1-(N_+-N_-)=\frac{\lambda_+Z_2-Z_3}{X_+}+\frac{Z_3-\lambda_-Z_2}{X_-}\geq \frac{Z_2}{X_+}.
\]
In particular, $N_+-N_-\leq1$. For $N_+-N_-\geq0$, we combine the preceding inequality with $4\omega\leq1$. For $N_+-N_-<0$, we have $4H\geq1$. In either case,
\[
 4H\geq \frac{Z_2}{X_+}\qquad\text{and}\qquad
 4H\geq1-4\omega
 =\frac{(X_+-X_-)^{2}}{(\sqrt{X_+}+\sqrt{X_-})^{4}}.
\]
In particular, $H\geq0$. On the event $1\leq T\leq2$, we have $X_+\leq2+Z_2$ and $X_+-X_-=(\lambda_++\lambda_-)T$. Since this event has fixed positive probability and $T$ is independent of $Z_2$, we obtain
\[
 \mathbb E[TH]\geq c\,\mathbb E\biggl[
    \frac{Z_2}{1+Z_2}+\frac{(\lambda_++\lambda_-)^{2}}{(1+Z_2)^{2}}\biggr].
\]
Set $\sigma=\sum_{j>2}\lambda_j^{2}$. Then $\mathbb EZ_2=\sigma$ and $\mathbb EZ_2^{2}=\sigma^{2}+2\sum_{j>2}\lambda_j^{4}\leq3\sigma^{2}$. For $\sigma>0$, Cauchy--Schwarz gives $\mathbb P(Z_2\geq\sigma/2)\geq1/12$. Hence the expectation of the first term is at least $c\sigma/(1+\sigma)$, a bound valid also for $\sigma=0$. By Jensen's inequality, the expectation of the second term is at least ${(\lambda_++\lambda_-)^{2}/(1+\sigma)^{2}}$. For $\sigma\geq1$, the first term alone has expectation bounded below by a positive numerical constant. If $\sigma\leq1$, then the sum of the two expectations is bounded from below by $c(\sigma+(\lambda_++\lambda_-)^{2})$. Since $D^{2}=\sigma+(\lambda_++\lambda_-)^{2}/2$ and $R^{2}=1/2$, we obtain \eqref{eq:guniv-gap} by undoing the normalization.
\end{proof}

\section{\bf Weighted estimates and comparison with planar solutions}\label{sec:balls}

The purpose of this section is to derive two differential inequalities for the quadratic projection of the rescaled solution. We denote by $\mathcal L=\Delta-y\cdot D$ the Ornstein--Uhlenbeck operator on $L^{2}(\mathsf g_n)$, and we set $S(z)=z\otimes z/|z|^{2}$ for $z\ne0$ and $S(0)=0$. We start with an interior estimate for the Hessian, in which the constant may depend on $n$, since it does not affect the choice of $d_*$. The constant in the weighted inverse estimate below, on the other hand, has to be independent of the dimension.

\begin{lemma}\label{lem:univ-coarse}
Let $0\leq d=p-2\leq 1/4$, and let $h$ be $p$-harmonic in $B_1$. Then $h\in W^{2,2}_{\loc}(B_1)$,
\[
 \|Dh\|_{L^{\infty}(B_{1/2})}+[Dh]_{C^{0,\frac12}(B_{1/2})}
 +\sup_{\substack{x\in B_{1/2}\\0<r<\frac18}}
 r^{\frac{1-n}{2}}\|D^{2}h\|_{L^{2}(B_r(x))}
 \leq K_n\|Dh\|_{L^{2}(B_1)},
\]
and
\begin{equation}\label{eq:univ-normalized}
 \Delta h+d\,S(Dh):D^{2}h=0\qquad\text{almost everywhere in }B_1 .
\end{equation}
\end{lemma}

\begin{proof}
We first prove the estimates for solutions $h$ of the regularized equation $\div((\varepsilon^{2}+|Dh|^{2})^{d/2}Dh)=0$. In this case, the function $(x,z)\mapsto h(x)+\varepsilon z$ is $p$-harmonic in $n+1$ variables and its gradient does not vanish. Hence it is smooth by \cite[p.~208]{Lew77} and \cite[Section~4]{Lind17}, and the equation implies $|\Delta h|\leq d|D^{2}h|$. Fix $x\in B_{1/2}$ and let $\zeta$ be a smooth cutoff function that equals one on $B_{1/8}(x)$ and is supported in $B_{1/4}(x)$. We set $\widetilde h=\zeta(h-(h)_{B_1})$. By the product rule and Poincar\'e's inequality, there is a function $g\geq0$ such that
\[
 |\Delta\widetilde h|\leq d|D^{2}\widetilde h|+g,\qquad
 \supp g\subset B_{1/4}(x)\setminus B_{1/8}(x),
 \qquad \|g\|_{L^{2}}\leq K_n\|Dh\|_{L^{2}(B_1)}.
\]
We now pass to a logarithmic scale. If we set $v(t,y)=e^{-3t/2}\widetilde h(x+e^{t}y)$, then $(\partial_t+\mathcal L+3/2)v=f$ with $f=\Delta v$. We write $P_j$ for the orthogonal projection in $L^{2}(\mathsf g_n)$ onto the space spanned by the Hermite polynomials of degree $j$. For $j\geq2$, an integration of the equation for $P_jv$ from $+\infty$ gives
\[
 P_jv(t)=-\int_0^{\infty} e^{-(j-\frac32)\tau}P_jf(t+\tau)\,\dd\tau.
\]
Here there is no contribution from infinity, since $\widetilde h$ is compactly supported and $v$ contains the factor $e^{-3t/2}$. Using Young's inequality on $(t_1,\infty)$ for each $j$ and summing over $j$ with the help of the identity $\|D^{2}v\|_{L^{2}(\mathsf g_n)}^{2}=\sum_{j\geq2}j(j-1)\|P_jv\|_{L^{2}(\mathsf g_n)}^{2}$, we arrive at
\[
 \|D^{2}v\|_{L^{2}((t_1,\infty)\times\mathsf g_n)}
 \leq 2\sqrt2\,\|f\|_{L^{2}((t_1,\infty)\times\mathsf g_n)}.
\]
The constant arises from the identity $\sup_{j\geq2}\sqrt{j(j-1)}/(j-3/2)=2\sqrt2$. Note that both norms are finite, as $\widetilde h$ is smooth with compact support and $n\geq2$. Now we insert the bound for $\Delta\widetilde h$ on the right-hand side, and since $2\sqrt2\,d<1$, the Hessian term can be absorbed. After that, we let $t_1$ tend to $-\infty$. To return to the original variables, we observe that a change of variables and Tonelli's theorem give, for every measurable function $\phi$,
\[
 \int_{\mathbb{R}}\int_{\mathbb{R}^{n}}
 |e^{\frac t2}\phi(x+e^{t}y)|^{2}\,\dd\mathsf g_n(y)\,\dd t
   = c_n\int_{\mathbb{R}^{n}}|\phi(z)|^{2} |z-x|^{1-n}\,\dd z.
\]
We apply this identity with $\phi=D^{2}\widetilde h$ and with $\phi=g$, and since $|z-x|\geq1/8$ on the support of $g$, the local Hessian bound follows. By Poincar\'e's inequality on balls and Campanato's characterization of H\"older continuity, this also gives the $C^{0,1/2}$ estimate for $Dh$.

We now consider an arbitrary weak solution $h$. On slightly smaller balls, we take the minimizers of the regularized energy with the boundary values of $h$. By uniqueness, the weak limit of these minimizers is $h$, and by minimality and the convergence of the regularized energy of $h$, the $L^{p}$ norms of their gradients converge. It follows that the minimizers converge strongly in $W^{1,p}$, and by local weak compactness and exhaustion, the estimates remain true for $h$. By interior regularity, \eqref{eq:univ-normalized} holds on $\{Dh\ne0\}$. On $\{Dh=0\}$, it holds almost everywhere as well, because $S(0)=0$ and $D^{2}h$ vanishes almost everywhere on this set.
\end{proof}

The weighted inverse estimate will be formulated in terms of the logarithmic time $s$. Given a function $W_0$ on $\mathbb{R}^{n}$, we consider $W(s,y)=e^{-ks}W_0(e^{s}y)$. We have $\partial_sW=-kW+y\cdot DW$, and therefore
\[
 (\partial_s+\mathcal L+k)W=\Delta W .
\]
Since $\mathcal L$ acts as multiplication by $-j$ on the Hermite polynomials of degree $j$, the projections $P_j$ from the proof of Lemma~\ref{lem:univ-coarse} satisfy $(P_jW)'+(k-j)P_jW=P_j\Delta W$. We also recall that $k=2-\delta$. This means that $k-2=-\delta$, while $|k-j|\geq\gamma$ for all $j\ne2$, and accordingly we use an exponential weight in $s$ with an exponent between $\delta$ and $\gamma$.

From now on, $\kappa\in C_c^{\infty}((-1/2,1/2))$ is a fixed nonnegative function with integral one. We set $\mu=3/4$ and $w(s)=e^{-\mu|s|}$ and define the weighted norm
\[
 \|f\|_{q,w}=\left(\int_{\mathbb{R}}\int_{\mathbb{R}^{n}}
             |w(s)f(s,y)|^{q}\,\dd\mathsf g_n(y)\,\dd s\right)^{\frac1q}.
\]
For tensor-valued $f$, we denote by $|f|$ the Euclidean norm. Since $\mu<\gamma$, the Hermite components of $W$ of degree $j\ne2$ can be controlled by $\Delta W$. On the other hand, for every $A\in\Sym$, the function $W=e^{\delta s}P_A$ is a solution with $\Delta W=0$ whose weighted norms are finite if $\delta<\mu$, and this is why the averaged quadratic projection occurs in the next estimate. We shall need the exponent $q=3/2$ for the planar Hardy inequality and $q=2$ for the mean-square bounds and Theorem~\ref{thm:tangent}. As $s\to-\infty$, the growth rate of the rescaled solution is at most $k-3/2=\gamma-1/2\leq\gamma/2$, and in the comparison with planar solutions we shall use a geometric mean to reduce the gradient shift to a factor $e^{-\gamma s/2}$. These two rates are admissible because $\gamma/2<\mu$, but the full factor $e^{-\gamma s}$ would grow too fast.

\begin{lemma}\label{lem:univ-gauss-inverse}
Suppose that $q=3/2$ or $q=2$ and that $k=2-\delta$ with $0\leq\delta\leq1/8$. Let the norms $\|\cdot\|_{q,w}$ of $W$, $DW$, and $D^{2}W$ be finite, and assume that $(\partial_s+\mathcal L+k)W=\Delta W=f$ in the sense of distributions, where $\|f\|_{q,w}<\infty$. Then we have
\begin{equation}\label{eq:univ-gauss-inverse}
 \|W\|_{q,w}+\|DW\|_{q,w}+\|D^{2}W\|_{q,w}
 \leq K\left(\|f\|_{q,w}+
       \left|\int_{\mathbb{R}}\kappa(s)\mathcal QW(s)\,\dd s\right|\right).
\end{equation}
The constant $K$ is independent of $n$ and of $k$.
\end{lemma}

\begin{proof}
Let us first estimate $W$ itself, where we treat successively the Hermite components of degree at most one, those of degree at least three, and the component of degree two. The norms of the projections $P_0$, $P_1$, and $P_2$ on $L^{q}(\mathsf g_n)$ are bounded independently of the dimension. Indeed, on each of the three corresponding Hermite spaces, Gaussian hypercontractivity bounds the $L^{q'}$ norm by a fixed multiple of the $L^{2}$ norm, so the claim follows by duality. For $j=0,1$, the equation $(P_jW)' +(k-j)P_jW=P_jf$ is integrated from $-\infty$. In this way, $P_jW$ is obtained from $P_jf$ by convolution with $e^{-(k-j)\tau}$, $\tau>0$, which is a bounded operation on the weighted space because $k-j>\mu$.

We next set $P_{\geq3}=I-P_0-P_1-P_2$ and $T_\tau=e^{\tau\mathcal L}$. By hypercontractivity, the semigroup maps $L^{q}$ into $L^{2}$ after some fixed time $\tau_q$. Combining this with the spectral theorem on $L^{2}$ and the inclusion $L^{2}\subset L^{q}$, we find that $\|T_\tau P_{\geq3}\|_{q\to q}\leq K_qe^{-3\tau}$ for $\tau\geq\tau_q$, and by enlarging the constant, we may assume that this bound also holds for $0\leq\tau\leq\tau_q$. Integrating the equation for $P_{\geq3}W$ from $+\infty$, we see that
\[
  P_{\geq3}W(s)
    =-\int_0^{\infty} e^{k\tau}T_\tau P_{\geq3}f(s+\tau)\,\dd\tau
\]
has weighted norm at most $K\|f\|_{q,w}$, because $3-k>\mu$. Let us justify these formulas. As test functions in the equation for $W$, we take products of a smooth compactly supported function of time, a Hermite polynomial, the Gaussian density, and a spatial cutoff. By H\"older's inequality and the Gaussian integrability of polynomials, the errors produced by the cutoff tend to zero as its radius goes to infinity, and we see that each Hermite component of $W$ solves the corresponding ordinary differential equation. For $j\ne2$, every nonzero solution of the homogeneous equation grows faster than $e^{\mu|s|}$ at one of the two ends, which is excluded by the weighted integrability of $W$. Since polynomials are dense in $L^{q'}(\mathsf g_n)$ and both sides of the formula for $P_{\geq3}W$ have the same Hermite components, this formula is proved.

To estimate the component of degree two, we also need the averaged projection of $W$. The matrix $M(s)=\mathcal QW(s)$ satisfies the equation $M'-\delta M=\mathcal Q f$. We integrate this equation from $\sigma\in\supp\kappa$ to $s$, multiply by $\kappa(\sigma)e^{\delta\sigma}$, and integrate in $\sigma$, which gives
\[
 M(s)\int\kappa(\sigma)e^{\delta\sigma}\,\dd\sigma
  = e^{\delta s}\int\kappa(\sigma)M(\sigma)\,\dd\sigma+
    \int\kappa(\sigma)e^{\delta\sigma}
         \int_{\sigma}^{s}e^{\delta(s-\tau)}\mathcal Q f(\tau)\,\dd\tau\,\dd\sigma.
\]
For $s\in[-1,1]$, the interval of integration in the last term is bounded, and for $|s|>1$ we can apply Young's inequality on each of the two half-lines, since $\mu-\delta\geq5/8$. We have thus estimated $P_{M(s)}$, which is the trace-free part of $P_2W$. The remaining part of $P_2W$ is radial and equal to
\[
 \frac{|y|^{2}-n}{2n}\mathbb E[(|G|^{2}-n)W(s,G)]
 =\frac{|y|^{2}-n}{2n}\mathbb E[f(s,G)] .
\]
Here the equality is obtained by two Gaussian integrations by parts. Since the $L^{q}(\mathsf g_n)$ norm of this polynomial does not exceed $(2n)^{-1/2}\|f(s)\|_{L^{q}(\mathsf g_n)}$, the bound for $W$ is proved.

The derivatives are estimated by means of maximal regularity in time. Let $Y=L^{q}(\mathsf g_n)$, and let $\mathcal L_q$ be the generator of $T_\tau$ on $Y$. According to \cite[(3.7)]{LunardiPallara}, we have
\[
 D(\mathcal L_q)=W^{2,q}(\mathsf g_n)
\]
with equivalent norms. The assumptions on $W$ imply that $wW\in L^{q}(\mathbb{R};D(\mathcal L_q))$ and that $\partial_s W=f-(\mathcal L_q+k)W$ belongs to $L^{q}_{\loc}(\mathbb{R};Y)$, where we only use that the norms are finite. As $|w'|\leq\mu w$ almost everywhere, the function $V=wW$ lies in $W^{1,q}(\mathbb{R};Y)$ and solves
\[
 (-\partial_s+1-\mathcal L)V=g\qquad\text{with}\qquad
 g=-wf+\Bigl(1+k-\frac{w'}{w}\Bigr)V ,
\]
where $\|g\|_{L^{q}(\mathbb{R};Y)}\leq\|f\|_{q,w}+4\|W\|_{q,w}$. We now localize this equation in time and then reverse the direction of time, which leads us to a Cauchy problem. Let $\phi\in C_c^{\infty}((-1,1))$ be a function whose translates $\phi_j(s)=\phi(s-j)$, $j\in\mathbb Z$, form a partition of unity. For $0<\tau<2$, we define $Z_j(\tau)=\phi_j(s)V(s)$, where $s=j+1-\tau$. The function $Z_j$ lies in $W^{1,q}((0,2);Y)\cap L^{q}((0,2);D(\mathcal L_q))$, vanishes near $\tau=0$, and solves the Cauchy problem
\[
 Z_j'(\tau)+(1-\mathcal L_q)Z_j(\tau)
   =\phi_j(s)g(s)-\phi_j'(s)V(s),\qquad Z_j(0)=0 .
\]
The semigroup $e^{-\tau}T_\tau$ is contractive on each $L^{a}$ with $1\leq a\leq\infty$, and it is analytic on $L^{2}$, as its generator is self-adjoint. Therefore, we may apply the maximal regularity theorem of Lamberton \cite{Lamberton} and obtain
\[
 \|(1-\mathcal L_q)Z_j\|_{L^{q}((0,2);Y)}
 \leq K_q\bigl(\|g\|_{L^{q}(I_j;Y)}+\|V\|_{L^{q}(I_j;Y)}\bigr),
 \qquad I_j=(j-1,j+1).
\]
Observe that $(1-\mathcal L_q)(\phi_j V)=\phi_j(1-\mathcal L_q)V$ and that no point of $\mathbb{R}$ belongs to more than two of the intervals $I_j$. Taking the sum of the $q$-th powers over $j$, we thus have
\[
 \|(1-\mathcal L)V\|_{L^{q}(\mathbb{R}\times\mathsf g_n)}
 \leq K_q\bigl(\|g\|_{L^{q}(\mathbb{R}\times\mathsf g_n)}+\|V\|_{L^{q}(\mathbb{R}\times\mathsf g_n)}\bigr).
\]
To control the derivatives of $V$ by $(1-\mathcal L)V$, we use Meyer's Gaussian Sobolev inequality
\[
 \|Dv\|_{L^{q}(\mathsf g_n)}+\|D^{2}v\|_{L^{q}(\mathsf g_n)}
 \leq K_q\|(1-\mathcal L)v\|_{L^{q}(\mathsf g_n)},
\]
which is a consequence of the graph norm equivalence in \cite[(3.7)]{LunardiPallara} and the resolvent bound $\|(1-\mathcal L_q)^{-1}\|_{Y\to Y}\leq1$. Since $D^{j} V=wD^{j}W$ for $j=1,2$, an integration of Meyer's inequality in $s$ gives \eqref{eq:univ-gauss-inverse}.

It remains to explain why the constants in Lamberton's theorem and in Meyer's inequality are independent of $n$. To this end, we apply both results on one fixed space, namely on $\{x:\sum_{j\geq1}2^{-j}x_j^{2}<\infty\}$ with the product of standard Gaussian measures, the Cameron--Martin space of which is $\ell^{2}$. On functions of the first $n$ coordinates, the semigroup and the norms of the first and second derivatives are the same as in the finite-dimensional case.
\end{proof}

Let us now localize the solution and derive the equation satisfied by the rescaled functions. Lemma~\ref{lem:univ-gauss-inverse} will then be applied to the differences of these functions and suitable comparison functions. For the remainder of this section, $h$ is assumed to be $p$-harmonic in $B_1$ and normalized by $M_2(h;B_1)=1$. This is no loss of generality in the proof of Theorem~\ref{thm}, since the estimate there is trivial for constant $h$, and otherwise we can achieve $M_2(h;B_1)=1$ by translation and scaling. We write $a=Dh(0)$ and fix a smooth cutoff function $\zeta$ supported in $B_{1/2}$ and equal to one on $B_{1/4}$. After subtracting the affine part of $h$ at the origin, we define
\[
 \widetilde h(x)=\zeta(x)(h(x)-h(0)-a\cdot x)\qquad\text{and}\qquad
 u_t(y)=e^{-kt}\widetilde h(e^{t} y).
\]
It follows from \eqref{eq:univ-normalized} that the function
\[
 \Psi=\Delta\widetilde h+dS(D\widetilde h+a):D^{2}\widetilde h
\]
is zero almost everywhere on $B_{1/4}$. Its support is therefore contained in $B_{1/2}\setminus B_{1/4}$, and Lemma~\ref{lem:univ-coarse} gives $\|\Psi\|_{L^{2}}\leq K_n$. Since $Du_v(y)=e^{-\gamma v}D\widetilde h(e^{v}y)$, $D^{2}u_v(y)=e^{\delta v}D^{2}\widetilde h(e^{v}y)$, and $S$ is homogeneous of degree zero, the definition of $\Psi$ gives, for every $v\in\mathbb{R}$,
\begin{equation}\label{eq:univ-rescaled}
 \Delta u_v=-dS(Du_v+e^{-\gamma v}a):D^{2}u_v+\Psi_v
 \qquad\text{with}\qquad \Psi_v(y)=e^{\delta v}\Psi(e^{v}y)
\end{equation}
almost everywhere in $\mathbb{R}^{n}$. Thus $u_v$ satisfies the normalized equation \eqref{eq:univ-normalized} with gradient shift $e^{-\gamma v}a$ and cutoff error $\Psi_v$. The error satisfies
\begin{equation}\label{eq:univ-annular-tail}
 \|\Psi_{t+\cdot}\|_{q,w}\leq K_n e^{\mu t},\qquad q=\frac32,\,2 .
\end{equation}
Indeed,
\[
 \|\Psi_v\|_{L^{q}(\mathsf g_n)}\leq\|\Psi_v\|_{L^{2}(\mathsf g_n)}
 \leq K_ne^{(\delta-\frac n2)v}\exp(-c e^{-2v}),
\]
so we integrate using $w(v-t)\leq e^{\mu t-\mu v}$. Also, $(\partial_s+\mathcal L+k)u_{t+s}=\Delta u_{t+s}$. We check the weighted integrability of $u_{t+s}$ and its first two spatial derivatives, as required in Lemma~\ref{lem:univ-gauss-inverse}. As $v\to-\infty$, the bounds for $\widetilde h$ and $D\widetilde h$ follow from $D\widetilde h(0)=0$ and Lemma~\ref{lem:univ-coarse}. The same lemma and the properties of the cutoff also give $\int_{B_b}|D^{2}\widetilde h|^{2}\leq K_n b^{n-1}$ for all $b>0$. We change variables in the Gaussian norm of $D^{2}u_v$ and split the integral into the ball of radius $e^{v}$ and the dyadic annuli around it, and this leads to
\[
 \|D^{2}u_v\|_{L^{2}(\mathsf g_n)}^{2}
 \leq K_n e^{(2\delta-n)v} e^{(n-1)v}
 \biggl(1+\sum_{j\geq0} 2^{(j+1)(n-1)}e^{-4^{j}/2}\biggr).
\]
Hence, for negative $v$, the norms of $u_v$, $Du_v$, and $D^{2}u_v$ in $L^{2}(\mathsf g_n)$ are bounded by $K_ne^{(3/2-k)v}$, which becomes integrable when multiplied by $w$. For $v\to\infty$, it suffices to use that $\widetilde h$ is compactly supported and bounded in the Euclidean $W^{2,2}$ norm.

To measure the quadratic part of the solution at scale $e^{t}$, we introduce the averaged projection
\[
 A(t)=\int_{\mathbb{R}}\kappa(s)\,\mathcal Q u_{t+s}\,\dd s .
\]
This is a smooth function of $t$, since $\kappa$ is smooth and $\mathcal Q u_s$ is locally integrable in $s$. For each $t$, we let $R,D,C,E,L$ be the quantities defined by \eqref{eq:guniv-cone} with $A=A(t)$, and we write $\Gamma(t)=e^{-\gamma t}|a|$. The next proposition contains a lower bound for $R'$ in the case where $A(t)$ is away from $\cone$ and an estimate of $A'$ in terms of a nearest point of $\cone$.

\begin{proposition}\label{prop:projection-comparison}
There are absolute constants $c,K>0$ and a constant $K_n$ depending only on $n$ such that the following estimates hold whenever $M_2(h;B_1)=1$ and $0<d<d_*$.
\begin{enumerate}[label=\textup{(\roman*)},leftmargin=*]
\item If $0<\eta\leq1$, then for almost every $t\leq0$ with $D\geq\eta R>0$, we have
\begin{equation}\label{eq:gu-far-drift}
 R'(t)\geq c\eta^{2}dR-Kd^{2}R-Kd\sqrt{R\Gamma(t)}-K_n e^{\mu t}.
\end{equation}
\item Let $t\leq0$ be such that $R>0$, and let $E=A(t)-C$, where $C\in\cone$ is any nearest point to $A(t)$. Then we have
\begin{equation}\label{eq:near-uniform-evolution}
 |A'(t)-\delta E|
 \leq Kd\Bigl(d+\frac DR\Bigr)D+Kd\sqrt{R\Gamma(t)}+K_n e^{\mu t}.
\end{equation}
\end{enumerate}
\end{proposition}

For the proof of both parts, we fix $t$ and put
\[
 b(s)=\frac{e^{\delta s}}{\int\kappa(\sigma)e^{\delta\sigma}\,\dd\sigma}
 \qquad\text{and}\qquad a_s=e^{-\gamma(t+s)}a .
\]
For $q=3/2$ and $q=2$, denote the left-hand side of \eqref{eq:univ-gauss-inverse} by
\[
 \|W\|_{X_q}=\|W\|_{q,w}
       +\bigl\|\,|DW|\,\bigr\|_{q,w}
       +\bigl\|\,|D^{2}W|\,\bigr\|_{q,w}.
\]
Here the gradient is measured in the Euclidean norm and the Hessian in the Hilbert--Schmidt norm.

For a symmetric matrix $A$, we write $S_A(z)=S(z):A$. If $A\in\Sym$, then $S_A(Ay)=N_A(y)$. In the proof of part~\textup{(i)}, the function $S_A$ is evaluated not at $AG$ but at a perturbation $AG+Z$, and we need to estimate the effect of $Z$ on the quadratic projection uniformly in the eigenvalues of $A$. The pointwise bound for the difference contains $|Z|/|AG|$, and the integrability of this quotient depends on the eigenvalues. We therefore integrate along an eigenvector belonging to an eigenvalue of largest modulus, and this is the reason why one derivative of $Z$ in that direction appears in the following lemma.

\begin{lemma}\label{lem:gu-slice}
Let $A\ne0$ be a symmetric $n\times n$ matrix, and let $\nu$ be a unit eigenvector of $A$ whose eigenvalue $\lambda$ satisfies $|\lambda|=\|A\|_{\mathrm{op}}$. Then, for $1<q<\infty$ and every vector field $Z$ with $Z,\partial_\nu Z\in L^{q}(\mathsf g_n)$, we have
\[
 \bigl|\mathcal Q\bigl(S_A(AG+Z)-S_A(AG)\bigr)\bigr|
 \leq K_q\min\bigl\{\|Z\|_{L^{q}(\mathsf g_n)}+
                   \|\partial_\nu Z\|_{L^{q}(\mathsf g_n)},\,\|A\|_{\mathrm{op}}\bigr\}.
\]
\end{lemma}

\begin{proof}
Let us decompose $G=x\nu+Y$ and $AG=\lambda x\nu+\xi$, where both $Y$ and $\xi=AY$ are orthogonal to $\nu$. If $z\ne0$, then $|S_A(z)-\lambda|\leq2|\lambda|\,|z-(z\cdot\nu)\nu|^{2}/|z|^{2}$, and since $(A-\lambda I)\nu=0$, it follows that
\[
 |DS_A(z)|=\frac{2|(A-S_A(z)I)z|}{|z|^{2}}
 \leq \frac{8|\lambda|\,|z-(z\cdot\nu)\nu|}{|z|^{2}}.
\]
We claim that, for every $v$ with $|v|\leq m$,
\[
 |S_A(\lambda x\nu+\xi+v)-S_A(\lambda x\nu+\xi)|
 \leq K|\lambda|\,
 \frac{m(|\xi|+m)}{(\lambda x)^{2}+(|\xi|+m)^{2}}.
\]
In the case $m=0$, the left-hand side vanishes, and the right-hand side is understood to be zero. Assume now that $m>0$. If $|\lambda x\nu+\xi|>2m$, then we obtain the claim by integrating the derivative along the segment joining the two arguments. Otherwise, the left-hand side does not exceed $2|\lambda|$, and the fraction on the right-hand side is bounded from below by a positive absolute constant.

We now use this bound on the lines parallel to $\nu$. For almost every $Y$, the restriction of $Z$ to the line through $Y$ has an absolutely continuous representative, and we choose $m=m(Y)=\sup_{|x|\leq1}|Z(x\nu+Y)|$. If $m(Y)>0$, then the integral over $x\in\mathbb{R}$ of $|\lambda|$ times the fraction equals $\pi m(Y)$. Therefore, the integral over $|x|\leq1$ of the absolute value of the difference is at most $Km(Y)$ for all values of $\lambda$ and $\xi$. Furthermore, by the one-dimensional Sobolev inequality on $[-1,1]$, we have
\[
 \|m\|_{L^{q}(Y)}\leq K_q\bigl(\|Z\|_{L^{q}(\mathsf g_n)}
                   +\|\partial_\nu Z\|_{L^{q}(\mathsf g_n)}\bigr).
\]
As test polynomials, we take the centered quadratic forms $Q_M(G)=G^{\mathsf T}MG-\operatorname{tr}M$, which satisfy
\[
 \Bigl\|\sup_{|x|\leq1}|Q_M(x\nu+Y)|\Bigr\|_{L^{q'}(Y)}\leq K_q|M|.
\]
Indeed, expanding $Q_M$ in powers of $x$, we can write it as the sum of a scalar multiple of $x^{2}-1$, the product of $x$ and a centered Gaussian linear form, and a centered quadratic form in $Y$, the last of which is estimated by \eqref{eq:gu-quadratic-test}. Using H\"older's inequality in $Y$, we can now control the integral of the difference against $Q_M$ over $|x|\leq1$. On the set $|x|>1$, we only need the bounds
\[
 |S_A(z+v)-S_A(z)|\leq K|\lambda|\min\Bigl\{1,\frac{|v|}{|z|}\Bigr\}
 \qquad\text{and}\qquad |AG|\geq |\lambda x|,
\]
together with H\"older's inequality. The first bound in the lemma now follows by taking the supremum over all trace-free $M$ with $|M|=1$, and the second one is a consequence of $|S_A|\leq|\lambda|$ and \eqref{eq:gu-quadratic-test}.
\end{proof}

\begin{proof}[Proof of Proposition~\ref{prop:projection-comparison}\textup{(i)}]
We remark that \eqref{eq:gu-rough} and \eqref{eq:gu-far-error} below are valid for every $t\leq0$, while the assumption $D\geq\eta R>0$ is needed only in the last step, when we take the inner product with $L$. We write $A=A(t)$ and denote by $W(s,y)=u_{t+s}(y)-b(s)P_A(y)$ the difference of the rescaled solution and its quadratic part. The function $b$ has been chosen in such a way that $\int\kappa(s)\mathcal QW(s)\,\dd s=0$, so the last term in \eqref{eq:univ-gauss-inverse} is zero. Moreover, as $P_A$ is harmonic and $b'=\delta b$, we have $(\partial_s+\mathcal L+k)W=\Delta W=\Delta u_{t+s}$, and the right-hand side can be expressed by \eqref{eq:univ-rescaled} with $v=t+s$ and $e^{-\gamma v}a=a_s$. We insert $D^{2}u_{t+s}=D^{2}W+b(s)A$ into this equation and observe that $|S(z):A|\leq\|A\|_{\mathrm{op}}\leq\sqrt2 R$. By Lemma~\ref{lem:univ-gauss-inverse} and the tail estimate \eqref{eq:univ-annular-tail}, we then obtain, for $q=3/2$ and $q=2$,
\[
 \|W\|_{X_q}\leq Kd\|W\|_{X_q}+KdR+K_n e^{\mu t}.
\]
Here we have also used that $\|e^{-\mu|s|}b(s)\|_{L^{q}(\mathbb{R})}\leq K$ for $0\leq\delta\leq1/8$. If $d_*$ is sufficiently small, then the first term on the right-hand side can be absorbed, and we obtain
\begin{equation}\label{eq:gu-rough}
 \|u_{t+s}-b(s)P_A\|_{X_q}\leq KdR+K_n e^{\mu t}.
\end{equation}

We next project the rescaled equation onto the trace-free quadratic polynomials and average in $s$. This yields
\[
 A'-\delta A=-d\int\kappa(s)\mathcal Q
 \bigl[S(Du_{t+s}+a_s):D^{2}u_{t+s}\bigr]\,\dd s
       +\int\kappa(s)\mathcal Q \Psi_{t+s}\,\dd s .
\]
In the first integral, we wish to replace $u_{t+s}$ by its quadratic part and to omit the shift $a_s$. The replacement of the Hessian by $b(s)A$ changes the integral by at most $K\|W\|_{X_{3/2}}$. For the gradient, let $A\ne0$, and let $s$ be in the support of $\kappa$. We apply Lemma~\ref{lem:gu-slice} with $q=3/2$ and $Z=(DW+a_s)/b(s)$ and multiply both bounds in the lemma by $b(s)$. In this way we see that the error from the gradient perturbation is at most
\[
 K\bigl(\|DW(s)\|_{L^{\frac32}(\mathsf g_n)}+\|D^{2}W(s)\|_{L^{\frac32}(\mathsf g_n)}
                          +\min\{R,\Gamma(t)\}\bigr).
\]
Here $K$ is an absolute constant, since $b(s)$ and $e^{-\gamma s}$ are bounded on the support of $\kappa$. We combine these bounds with \eqref{eq:gu-rough} and use that $S_A(AG)=N_A(G)$ and $\int\kappa(s)b(s)\,\dd s=1$ to conclude that
\begin{equation}\label{eq:gu-far-error}
 |A'-\delta A+d\mathcal QN_A|
 \leq Kd^{2}R+Kd\min\{R,\Gamma(t)\}+K_n e^{\mu t}.
\end{equation}
If $A=0$, then this follows from \eqref{eq:gu-rough} and $N_0=0$. We also need the derivative of $R$. At almost every $t$ with $R>0$, both $A$ and $R$ are differentiable, and $R'=L:A'$ for any choice of extreme unit eigenvectors, as can be seen by inserting the eigenvectors chosen at $t$ into the Rayleigh quotients at $t+\tau$ and letting $\tau$ tend to zero from both sides.

Finally, we take the inner product of \eqref{eq:gu-far-error} with $L$ and recall that $L:A=R$. Replacing $\delta$ by $d/2$ produces an error of at most $Kd^{2}R$ and leaves the term $d\,L:\Phi(A)$, which is estimated from below by \eqref{eq:guniv-gap} if $D\geq\eta R>0$. Since $\min\{R,\Gamma(t)\}\leq\sqrt{R\Gamma(t)}$, this proves \eqref{eq:gu-far-drift}.
\end{proof}

In the proof of part~\textup{(ii)}, the rescaled solution is compared with the sum of a planar solution and a quadratic function. Let $C\in\cone\setminus\{0\}$. We write $y=(y',y'')$, where $y'\in\operatorname{im}C$ and $y''\in\ker C$, and set $\rho=|y'|$. Moreover, for a scalar function $v$ and a constant vector $g$, let
\[
 \mathcal N_g(v)=S(Dv+g):D^{2}v\qquad\text{and}\qquad \mathcal N=\mathcal N_0.
\]
For the rest of this section, the integrability exponent will be $3/2$. In the following lemma, we study how the quadratic projection of $\mathcal N(U_C)$ changes if we add to $U_C$ a function $P_F$ with $F$ of the form $\lambda I_2\oplus B$. Before projection, the change of $\mathcal N(U_C)$ may contain a nonzero term that is linear in $F$. After projection, however, there is a quadratic bound, which is due to the symmetry $U_C(Jy)=-U_C(y)$ in \eqref{eq:guniv-planar}.

\begin{lemma}\label{lem:near-model-cancellation}
Let $C\in\cone$ be such that $R=|C|>0$, and let $U=U_C$. Let $F$ be of the form $F=\lambda I_2\oplus B$ in the splitting $\operatorname{im}C\oplus\ker C$, where $\lambda\in\mathbb{R}$ and $B$ is a symmetric matrix on $\ker C$. Then the estimate
\[
 \bigl|\mathcal Q\bigl(\mathcal N(U+P_F)-\mathcal N(U)\bigr)\bigr|
 \leq \frac{K|F|^{2}}{R}
\]
holds with an absolute constant $K$.
\end{lemma}
\begin{proof}
Let $D_{y'}$ stand for the derivative with respect to $y'$, and let $z=D_{y'}U$, $H=D_{y'}^{2}U$, $\ell=\lambda y'$, and $\ell_\perp=By''$. For each $y$ with $\rho>0$, we define $S_H(v)=S(v):H$ for $v\in\mathbb{R}^{2}$ and
\[
 \psi(v)=\frac{|v|^{2}}{|v|^{2}+|\ell_\perp|^{2}}.
\]
In the case $\ell_\perp=0$, we put $\psi(0)=0$. Note that the product $\psi(v)S_H(v)$ is zero at $v=0$, since $S(0)=0$ by our convention. The planar Hessian contributes the term $\psi(z+\ell)S_H(z+\ell)$ to $\mathcal N(U+P_F)$. Two terms will be treated separately, namely
\[
 L_F(y)=DS_H(z)[\ell]+\lambda\qquad\text{and}\qquad
 g_0(y)=-\frac{|\ell_\perp|^{2}}{|z|^{2}+|\ell_\perp|^{2}}S_H(z).
\]
Here the derivative $DS_H$ is taken with $H$ fixed. Away from the axis, $L_F$ is the first variation of $\mathcal N$ at $U$ in the direction of $P_F$. It depends linearly on $F$ and is zero for $\lambda=0$, but in general it does not vanish. This can be seen, for example, on the lines about which $U$ is even, where $\ell$ is parallel to $z$ and hence $L_F=\lambda$. The term $g_0$ describes the influence of $\ell_\perp$ on the planar Hessian term in the case $\ell=0$. By \eqref{eq:guniv-planar}, we have $|g_0|\leq K|\ell_\perp|^{2}\rho^{\delta-2}/R$. However, integrating this bound would produce a factor $1/\delta$, since $\int_{\{\rho<1\}}\rho^{\delta-2}\,\dd y'=2\pi/\delta$. For these reasons, when we project $L_F$ and $g_0$, we make use of the quarter-turn symmetry of $U$ before we take absolute values. Only the remaining part of $\mathcal N(U+P_F)-\mathcal N(U)$ will be estimated in norm.

Let us first show that $\mathcal Q L_F=0$. By homogeneity, $L_F=L_F(y'/\rho)$ is a function of the direction of $y'$ alone. We denote by $J$ the rotation by $\pi/2$ in the plane. From $U(Jy')=-U(y')$, we get $z(Jy')=-Jz(y')$ and $H(Jy')=-JH(y')J^{\mathsf T}$, and consequently $L_F(Jy')=L_F(y')$. Therefore, the average of $\theta\otimes\theta\,L_F(\theta)$ over the unit circle equals the average of $L_F$ multiplied by $I_2/2$. Since $\mathbb E\rho^{2}=2$, the centered planar quadratic moments of $L_F$ are thus equal to zero, and for the other centered moments this follows from independence and symmetry.

Next, we consider the function $g_0$, whose integrals against quadratic polynomials exist because $|g_0|\leq |H|$. We test it, as in \eqref{eq:gu-quadratic-test}, against $y^{\mathsf T}My$ and keep $y''$ fixed. As $g_0$ changes sign under $y'\mapsto Jy'$, we may replace the test polynomial by its average over the four planar rotations with alternating signs. Here the constant, the mixed, and the radial terms drop out, and what remains is $(y')^{\mathsf T}\bigl(M_{11}-\tfrac12\operatorname{tr}(M_{11})I_2\bigr)y'$, where $M_{11}$ denotes the planar block of $M$. If $|M|=1$, then this polynomial is bounded in absolute value by $\rho^{2}$. Together with the planar bounds $|z|\geq cR\rho^{\gamma}$ and $|H|\leq KR\rho^{-\delta}$, this implies that
\[
 |\mathcal Qg_0|\leq \mathbb E[\rho^{2} |g_0|]
 \leq \frac{K}{R}\mathbb E[\rho^{\delta}|\ell_\perp|^{2}]
 \leq \frac{K|F|^{2}}{R} .
\]
In the last step, we have used the independence of $G'$ and $G''$ and the identity $\mathbb E|BG''|^{2}=|B|^{2}$.

Finally, we have to estimate the function
\[
 g_1=\mathcal N(U+P_F)-\mathcal N(U)-L_F-g_0 .
\]
We choose an absolute constant $c_0>0$ so small that $|F|\rho^{\delta}\leq c_0 R$ implies $|\ell|\leq |z|/2$. Let us first consider the set where $|F|\rho^{\delta}\leq c_0 R$. As $g_0=(\psi(z)-1)S_H(z)$, we can write $g_1$ as the sum of the Taylor remainder of $S_H$, the increment of $(\psi-1)S_H$ from $z$ to $z+\ell$, and a term which is due to the Hessian of $P_F$. The absolute value of the Taylor remainder does not exceed $K|H||\ell|^{2}/|z|^{2}$, and to estimate the increment, we note that, along the segment between $z$ and $z+\ell$,
\[
 |D[(\psi-1)S_H](v)|
 \leq K\frac{|H|}{|z|}
             \min\Bigl\{1,\frac{|\ell_\perp|^{2}}{|z|^{2}}\Bigr\}.
\]
The third term is $S((z+\ell,\ell_\perp)):F-\lambda$, which is bounded in absolute value by $K|F|\min\{1,|\ell_\perp|^{2}/|z|^{2}\}$. We add the three bounds, using $|H||\ell|/|z|\leq K|\lambda|$ and the elementary inequality $\min\{1,b^{2}\}\leq b$ for $b\geq0$, and get
\[
 |g_1|\leq K\frac{|F|^{2}}{R}\rho^{\delta}
          +K\frac{|F|}{R}|\ell_\perp|\rho^{-\gamma}.
\]
On the set where $|F|\rho^{\delta}>c_0 R$, it is enough to bound each term in $g_1$ separately. Here $|H|\leq K|F|$ and $|DS_H(z)[\ell]|\leq K|\lambda|$, and thus $|g_1|\leq K|F|\leq K|F|^{2}\rho^{\delta}/R$. For $0\leq\delta\leq 1/8$ and $\gamma=1-\delta$, the $L^{3/2}(\mathsf g_n)$ norms of $\rho^{\delta}$ and $\rho^{-\gamma}$ are uniformly bounded. By the independence of $G'$ and $G''$, we therefore have $\|g_1\|_{L^{3/2}(\mathsf g_n)}\leq K|F|^{2}/R$, and the assertion follows from \eqref{eq:gu-quadratic-test}.
\end{proof}

\begin{proof}[Proof of Proposition~\ref{prop:projection-comparison}\textup{(ii)}]
Let $t\leq0$ be such that $R>0$, let $C=RL$ be a nearest point, and let $E=A(t)-C$. In contrast to part~\textup{(i)}, we now compare $u_{t+s}$ with $U_C+b(s)P_E$ and set
\[
 W(s,y)=u_{t+s}(y)-U_C(y)-b(s)P_E(y).
\]
Both of the subtracted functions satisfy the rescaling identity, and they belong to $X_{3/2}$ by Lemma~\ref{lem:guniv-planar} and $\delta<\mu$. Since $\mathcal QU_C=C$ and $A(t)=C+E$, we also have $\int\kappa(s)\mathcal QW(s)\,\dd s=0$.

The estimate for $\Delta W$ below contains the term $Kd|DW|/\rho$, which will be controlled by a planar Hardy inequality for vector fields $Z$. An arbitrary pole is allowed for later use in Section~\ref{sec:proof}. More precisely, for $q=3/2$ and every $y_0'\in\mathbb{R}^{2}$, we have
\begin{equation}\label{eq:near-hardy}
 \Bigl\|\frac{Z}{|y'-y_0'|}\Bigr\|_{L^{q}(\mathsf g_n)}
 \leq K\bigl(\|Z\|_{L^{q}(\mathsf g_n)}+\|D_{y'}Z\|_{L^{q}(\mathsf g_n)}\bigr).
\end{equation}
To prove this, we apply the classical planar Hardy inequality with pole $y_0'$ to the function $|Z|e^{-|y'|^{2}/(2q)}$ and integrate in $y''$. Here we have to control the term that arises when the derivative falls on the Gaussian factor. For this purpose, we set $X=(1+|y'|^{2})^{1/2}$. By integrating the planar divergence of $y'X^{q-2}|Z|^{q} e^{-|y'|^{2}/2}$, we obtain the inequality
\[
 \int X^{q}|Z|^{q}\,\dd\mathsf g_n
 \leq 3\int |Z|^{q}\,\dd\mathsf g_n
 +q\int X^{q-1}|Z|^{q-1}|D_{y'}Z|\,\dd\mathsf g_n .
\]
Young's inequality now gives \eqref{eq:near-hardy} for smooth fields with compact support, and the general case follows by density.

We write $z=D_{y'}U_C$ and $H=D_{y'}^{2}U_C$. The planar estimates give $|H|/|z|\leq K/\rho$, and for every vector $\xi$ we have $|S(z+\xi)-S(z)|\leq K\min\{1,|\xi|/|z|\}$. With the choice $\xi=DW+b(s)Ey+a_s$, we arrive at
\begin{align*}
 |\mathcal N_{a_s}(u_{t+s})-\mathcal N(U_C)|
 &\leq |D^{2}W|+Kb(s) D+
      K\frac{|DW|+b(s)|Ey|}{\rho}\\
 &\quad +K\sqrt{R\Gamma(t)}\,e^{-\frac{\gamma s}{2}}
                        \rho^{-\frac{1+\delta}{2}}.
\end{align*}
The last term arises from the geometric mean of $R\rho^{-\delta}$ and $|a_s|/\rho$. Since $E=\lambda_0 I_2\oplus B_0$, Gaussian independence gives $\bigl\|\,|Ey|/\rho\,\bigr\|_{L^{3/2}(\mathsf g_n)}\leq KD$. Both this estimate and \eqref{eq:near-hardy} require an exponent below two. The functions $e^{\delta s}$ and $e^{-\gamma s/2}$ have uniformly bounded norms in $L^{3/2}(\mathbb{R},e^{-3\mu|s|/2}\,\dd s)$. Combining \eqref{eq:near-hardy}, Lemma~\ref{lem:univ-gauss-inverse} applied to $W$, and \eqref{eq:univ-annular-tail}, we obtain
\begin{equation}\label{eq:near-W-control}
 \|W\|_{X_{3/2}}
 \leq Kd\bigl(D+\sqrt{R\Gamma(t)}\bigr)+K_n e^{\mu t}.
\end{equation}
Indeed, as $\operatorname{tr}E=0$, the function $W$ satisfies $\Delta W=-d(\mathcal N_{a_s}(u_{t+s})-\mathcal N(U_C))+\Psi_{t+s}$. If $d$ is sufficiently small, then the term consisting of $Kd$ times the norm of $W$ can be absorbed.

When we project the equation, only the values $s\in\supp\kappa$ matter, and for these, $b(s)$ and $e^{-\gamma s}$ are bounded. Let $F=b(s)E$ and $V=U_C+P_F$. On the set where $|F|\rho^{\delta}\leq c_0 R$, the component of $DV$ in $\operatorname{im}C$ has length at least $|z|/2$, and we have $|D^{2}V|\leq KR\rho^{-\delta}$. On this set, we therefore have
\[
 |\mathcal N_{a_s}(u_{t+s})-\mathcal N(V)|
 \leq |D^{2}W|+K\frac{|DW|}{\rho}+
              K\sqrt{R\Gamma(t)}\,\rho^{-\frac{1+\delta}{2}}.
\]
On the complement, we have $|D^{2}V|\leq K|F|$, and thus the left-hand side of the last display does not exceed $|D^{2}W|+K|F|^{2}\rho^{\delta}/R$ there. After projection, we estimate the contribution of $\mathcal N(V)-\mathcal N(U_C)$ by Lemma~\ref{lem:near-model-cancellation}, while for the other terms we use \eqref{eq:gu-quadratic-test}, \eqref{eq:near-hardy}, and \eqref{eq:near-W-control}. Collecting these bounds, we find that
\[
 \int\kappa(s)\bigl|\mathcal Q\bigl(\mathcal N_{a_s}(u_{t+s})
                        -\mathcal N(U_C)\bigr)\bigr|\,\dd s
 \leq K\Bigl(d+\frac DR\Bigr)D+K\sqrt{R\Gamma(t)}+K_n e^{\mu t}.
\]
Since $U_C$ is $k$-homogeneous and satisfies $\mathcal Q U_C=C$, we also have $\mathcal Q\Delta U_C=-\delta C$. We now subtract the projected equation for the fixed profile $U_C$ from that for $u_{t+s}$ and take the average in $s$, which leads to
\[
 \begin{aligned}
 A'(t)-\delta E
  &=-d\int\kappa(s)\,\mathcal Q
    \bigl(\mathcal N_{a_s}(u_{t+s})-\mathcal N(U_C)\bigr)\,\dd s\\
  &\quad+\int\kappa(s)\,\mathcal Q \Psi_{t+s}\,\dd s .
 \end{aligned}
\]
The first integral is estimated by the preceding bound, and the second one by \eqref{eq:univ-annular-tail}. As the nearest point $C$ was arbitrary, this completes the proof of \eqref{eq:near-uniform-evolution}.
\end{proof}

\section{\bf Sharp gradient estimates and limits at critical points}\label{sec:proof}

This section is devoted to the proofs of Theorems~\ref{thm}, \ref{thm:tangent}, and \ref{thm:critical-set} and of Corollaries~\ref{cor:cpprime} and \ref{cor:global}. The notation of Section~\ref{sec:balls} is kept.

Let us first collect the conditions on $d_*$, none of which depends on the dimension. We assume that $d_*\leq\min\{1/4,d_1\}$. Moreover, $d_*$ is chosen so small that the absorptions in \eqref{eq:gu-rough}, in \eqref{eq:near-W-control}, and in the proof of Theorem~\ref{thm:tangent} are possible, that the conditions following the choice of $\eta$ below are satisfied, and that the inversion in Lemma~\ref{lem:correct} can be carried out. The function $\kappa$ is fixed independently of the dimension. Constants depending on $n$ appear, for instance, in the additive errors, the initial bounds, the inequality $|A|\leq\sqrt{2n}\,R$, and the passage to balls, but they do not affect $d_*$. We finally remark that the condition $d_*\leq1/4$ already implies the bounds $p\leq3$, $\beta(p)<1$, and $(p-1)\gamma(p)<2$, which are used in Sections~\ref{sec:intro} and \ref{sec:natural}.

\begin{proof}[Proof of Theorem~\ref{thm}]
We fix an arbitrary center, and our aim is to integrate the two differential inequalities in Proposition~\ref{prop:projection-comparison} from a fixed scale down to small scales. By translation and scaling, it is enough to consider the ball $B_1$ under the normalization $M_2(h;B_1)=1$. We write $a=Dh(0)$ and $m=|a|$, which gives $\Gamma(t)=m e^{-\gamma t}$, and we consider times $t\leq t_0=\log(1/32)$. By Lemma~\ref{lem:univ-coarse} and the properties of the cutoff, we have $|A(t_0)|+m\leq K_n$.

Let $\eta\in(0,1]$ be a numerical constant, which will be chosen below. If $0<D\leq\eta R$, then part~\textup{(ii)} of the proposition shows that, up to errors involving $\Gamma$ and $e^{\mu t}$, we have $D'\geq\delta D/2$ and $R'\geq-\delta D/4$, and hence $R+D$ is almost nondecreasing. If $D\geq\eta R$, however, then part~\textup{(i)} gives a lower bound only for $R'$ and not for $D'$. To treat the two cases simultaneously, we truncate $D$ and consider $T=\min\{D,\eta R\}$ and $\Lambda=R+T$. We are going to prove that, in both cases, the inequalities \eqref{eq:gauss-integrated-drift} below hold for $T$ and $\Lambda$ at almost every time. The functions $R$, $D$, $T$, and $\Lambda$ are locally Lipschitz continuous, and for almost every $t$ with $R>0$ there holds
\[
 R'=L:A'\qquad\text{and}\qquad D'=\frac{E:A'}{D}\quad\text{if }D>0 .
\]
To see this, recall that $R$ is the maximum of $L:A$ over all rotations $L$ of the unit planar matrix. At a point of differentiability, we compare with any maximizer from both sides and obtain the first identity, even if the extreme eigenvalues are repeated. The second identity follows by differentiating $D^{2}=|A|^{2}-R^{2}$. In the cases $D=0$ and $R=0$, we use the fact that a locally Lipschitz function has vanishing derivative almost everywhere on its zero set. Applying this fact to $D-T$ and $\eta R-T$, we see that, almost everywhere on the set where the two branches coincide, either of them may be differentiated.

The quotient $\delta/d$ lies between two positive numerical constants. We may therefore first fix $\eta>0$ such that $K\eta dD$ does not exceed $\delta D/8$, and then choose $d_*>0$ so small that $Kd^{2}D$ satisfies the same bound and that $Kd^{2}\leq c\eta^{2} d/2$ in \eqref{eq:gu-far-drift}. As $L:E=0$, the comparison near the cone gives
\[
 \begin{aligned}
 R'&\geq-Kd\Bigl(d+\frac DR\Bigr)D-Kd\sqrt{R\Gamma}-K_ne^{\mu t},\\
 D'&\geq\delta D-Kd\Bigl(d+\frac DR\Bigr)D-Kd\sqrt{R\Gamma}-K_ne^{\mu t}
 \end{aligned}
\]
when $0<D\leq\eta R$. If $D=0<R$, then the first inequality follows from \eqref{eq:near-uniform-evolution} with $E=0$, and $T'=0$ at almost every such time. If $D\geq\eta R>0$, then we differentiate $\Lambda=(1+\eta)R$ and $T=\eta R$, where only the lower bound for $R'$ away from the cone is used. Finally, both $\Lambda'$ and $T'$ vanish at almost every time with $R=0$. Combining these estimates and enlarging $K_n$, we conclude that, for some numerical constant $c>0$,
\begin{equation}\label{eq:gauss-integrated-drift}
 \Lambda'\geq-Kd\sqrt{\Lambda\Gamma}-K_ne^{\mu t}\qquad\text{and}\qquad
 T'\geq cdT-Kd\sqrt{\Lambda\Gamma}-K_ne^{\mu t} .
\end{equation}
We divide the first inequality by $2\sqrt{1+\Lambda}$ and integrate from $t$ to $t_0$. This yields
\[
 \sqrt{1+\Lambda(t)}
 \leq K_n+Kd\int_t^{t_0}\sqrt m\,e^{-\frac{\gamma s}{2}}\,\dd s
 \leq K_n+Kd\sqrt{\Gamma(t)} .
\]
In particular,
\begin{equation}\label{eq:gauss-integrated-amplitude}
 R(t)\leq K_n+Kd^{2} m e^{-\gamma t}.
\end{equation}

Before we can use this bound, we have to pass from the weighted norms to integrals over balls. Suppose that $V_s(y)=e^{-ks}V_0(e^{s}y)$. If $0<s<1/2$, then the Gaussian density has a positive lower bound on $e^{-s}B_2$ depending only on $n$, and the time weight is bounded away from zero as well. After a change of variables and an integration in time, we thus obtain, for $j=0,1,2$,
\[
 \|D^{j}V_0\|_{L^{q}(B_2)}
 \leq K_n\|D^{j} V_s\|_{L^{q}((0,\frac12)\times\mathbb{R}^{n},\,\dd s\,\dd\mathsf g_n)} .
\]
Here $B_2$ may be replaced by any other fixed ball. We shall use this estimate for $V_s=u_{t+s}-b(s)P_{A(t)}$, which is of the required form because $b(s)=e^{(2-k)s}b(0)$. Let $r=e^{t}$, and note that $\zeta=1$ on $B_{2r}$. Using \eqref{eq:gu-rough} with $q=2$ together with the bounds $|A| \leq \sqrt{2n}\,R$ and $b(0)\leq e^{\delta/2}$, we deduce that
\begin{equation}\label{eq:gauss-mean-square}
 \left(\frac{1}{|B_{2r}|}\int_{B_{2r}}|Dh-a|^{2}\,\dd x\right)^{\frac12}
 \leq K_n r^{\gamma}\bigl(R(t)+e^{\mu t}\bigr).
\end{equation}
By \eqref{eq:gauss-integrated-amplitude} and the preliminary local gradient bound for $h$, this implies that
\begin{equation}\label{eq:gauss-prestop}
 \sup_{B_r}|Dh|\leq K_n(r^{\gamma}+m),\qquad 0<r\leq \frac1{32} .
\end{equation}
Note that the preliminary estimate is applied to $h$ itself on $B_{2r}$, so we do not need any equation for $h-a\cdot x$.

Our next claim is that $|Dh(x)-a|\leq K_n|x|^{\gamma}$ for all $x\in B_{1/2}$. If $m=0$, this is a consequence of \eqref{eq:gauss-prestop} and, for $|x|\geq1/32$, of the preliminary gradient bound. Suppose that $m>0$, and set $\ell=\min\{1/32,m^{1/\gamma}\}$. The preliminary bound gives $m\leq K_n$, and hence $K_n^{-1}m\leq\ell^{\gamma}\leq m$. We begin with the points for which $|x|$ is much smaller than $\ell$, where $Dh$ remains close to $a$. Let $v(y)=(h(\ell y)-h(0))/(\ell m)$, which is a $p$-harmonic function on $B_1$ with $|Dv(0)|=1$ and $\|Dv\|_{L^{\infty}(B_1)}\leq K_n$. Owing to the preliminary $C^{0,1/2}$ estimate for $Dv$ on $B_{1/2}$, we can find a fixed $\theta_n>0$ such that $1/2\leq |Dv|\leq 2$ on $B_{2\theta_n}$. Thus $v$ is smooth on this ball, see \cite[p.~208]{Lew77} and \cite[Section~4]{Lind17}. Moreover, the coefficients $I+d\,Dv\otimes Dv/|Dv|^{2}$ of the normalized equation have uniformly bounded $C^{0,1/2}$ norm, so interior Schauder estimates yield $\|D^{2}v\|_{L^{\infty}(B_{\theta_n})}\leq K_n$. In terms of $h$, this means that, for $|x|\leq\theta_n\ell$,
\[
 |Dh(x)-a|\leq K_n \frac{m|x|}{\ell}\leq K_n |x|^{\gamma} .
\]
If $\theta_n\ell\leq|x|\leq\ell$, the claim follows from \eqref{eq:gauss-prestop} with $r=\ell$ and from $m\leq K_n\ell^{\gamma}$. For $\ell<|x|\leq1/32$, we have $m=\ell^{\gamma}$, and we obtain the claim from \eqref{eq:gauss-prestop} with $r=|x|$ and the continuity of $Dh$. For $|x|\geq1/32$, we can again use the preliminary gradient bound. For the comparison of the gradients at two arbitrary points, we apply the claim on balls of a fixed radius centered at points of $B_{1/2}$, and after scaling back, we obtain the $C^{0,\gamma}$ estimate for the gradient with constant $K_n$.

We still have to prove that the exponent is sharp. For this purpose, let $U=U_C$ be as in Lemma~\ref{lem:guniv-planar} with some $C\ne0$. By \eqref{eq:guniv-planar}, we have $DU(0)=0$ and $|DU|\geq c|C|\rho^{\gamma}$, which shows that $DU\notin C^{0,\alpha}(B_1)$ for every $\gamma<\alpha\leq1$.
\end{proof}

\begin{proof}[Proof of Corollary~\ref{cor:cpprime}]
We only have to check the hypothesis of the reduction theorem \cite[Theorem~2]{ATU18}. Let $h\in W^{1,p}(B_1)$ be $p$-harmonic and bounded. If $x\in B_{1/2}$, then Theorem~\ref{thm} on $B_{1/4}(x)$ and Caccioppoli's inequality give
\[
 [Dh]_{C^{0,\gamma}(B_{1/8}(x))}\leq K_nM_p(h;B_{1/4}(x))
 \leq K_{n,p}\|Dh\|_{L^{p}(B_{3/4})}\leq K_{n,p}\|h\|_{L^{\infty}(B_1)},
\]
with a constant $K_{n,p}$ depending only on $n$ and $p$. A comparison of $Dh(x)$ with the mean of $Dh$ over $B_{1/8}(x)$ shows that $\|Dh\|_{L^{\infty}(B_{1/2})}$ has the same bound. As a result, we can also bound the H\"older quotient of $Dh$ for two points of $B_{1/2}$ at distance at least $1/8$. We have thus proved that
\[
 \|h\|_{C^{1,\gamma}(B_{1/2})}\leq K_{n,p}\|h\|_{L^{\infty}(B_1)} .
\]
As $1/(p-1)<\gamma<1$, we can apply the reduction theorem in the form given in \cite[Theorem~A]{LL26} with the exponent $\gamma$ and with a constant that depends only on $n$ and $p$. This completes the proof of the corollary.
\end{proof}

\subsection*{Linearization at a planar solution}
We now prepare the proof of \eqref{eq:tangent-fast}. If the center is a critical point, then $\Gamma=0$, but the right-hand side of \eqref{eq:near-uniform-evolution} still contains the term $Kd^{2}D$, which is linear in $D$. Because of this term, an integration would give no better rate than $r^{1-\gamma-Kd^{2}}$. The reason why such a term appears is that, in general, $P_E$ does not solve the linearized equation at $U_C$. We shall therefore replace $P_E$ by a function that has the same quadratic projection, is homogeneous of degree two, and solves the linearized equation.

We fix $C\in\cone\setminus\{0\}$ and write $R=|C|$ and $U=U_C$. As before, let $y=(y',y'')$ in the splitting $\operatorname{im} C\oplus\ker C$, and let $\rho=|y'|$. For $\rho>0$, we define
\[
 L_C H=S(DU):D^{2}H+DS(DU)[DH]:D^{2}U .
\]
Thus $L_C H$ is the first variation of $\mathcal N$ at $U$ in the direction of $H$, and only the first two entries of $DH$ and the planar block of $D^{2}H$ enter into it. By \eqref{eq:guniv-planar}, we have $\|DS(DU)\|_{\rm op}\,|D^{2}U|\leq K/\rho$, where the operator norm is that of linear maps from vectors to Hilbert--Schmidt matrices.

\begin{lemma}\label{lem:correct}
Suppose that $E=\lambda I_2\oplus B$ is symmetric and trace-free. Then there is a function $H=H(C,E)$, depending linearly on $E$, of the form
\[
 H=P_E+\frac{\ell}{2n}|y|^{2}+\rho^{2}\psi(\theta),
\]
where $\theta$ is the polar angle of $y'$ and $\psi$ is a function with period $\pi/2$ and mean zero, such that
\[
 \Delta H+d L_C H=0,\qquad \mathcal Q H=E,\qquad
 |\ell|+\|\psi\|_{C^{2}}\leq Kd|\lambda|.
\]
Here the equation holds away from the axis. In addition, we have $H\in C^{1,1}_{\loc}(\mathbb{R}^{n})$, $|D^{2}H|\leq K|E|$, $|D_{y'}H|\leq K|E|\rho$, and $D_{y''}H=(B+\ell I_{n-2}/n)y''$.
\end{lemma}
\begin{proof}
As $U$ changes sign under a quarter-turn and $\mathcal N$ is odd and orthogonally invariant, $L_C$ maps every function invariant under a planar quarter-turn to a function with the same symmetry. In particular, this applies to the solution that we are looking for. For $\rho=1$, the equation takes the form
\[
 \ell+\psi''+4\psi=-dL_C\big(P_E+\ell |y|^{2}/(2n)+\rho^{2}\psi\big).
\]
The unknowns are a number $\ell\in\mathbb{R}$ and a $C^{2}$ function $\psi$ of period $\pi/2$ with mean zero. The mean of the left-hand side is $\ell$, and the operator $\partial_\theta^{2}+4$ has trivial kernel and a bounded inverse on functions of period $\pi/2$ with mean zero, so the left-hand side defines an isomorphism from the space of all such pairs $(\ell,\psi)$ onto the space of continuous functions of period $\pi/2$. As for the right-hand side, its norm does not exceed $Kd(|\lambda|+|\ell|+\|\psi\|_{C^{2}})$, and the operator norm of the part that is linear in the unknowns is at most $Kd$. Therefore, if $d$ is less than an absolute constant, we can solve the equation by the contraction principle, and the solution satisfies the stated bound. By homogeneity, the equation is then satisfied everywhere away from the axis.

Considered as a function of $y'$, the term $\rho^{2}\psi(\theta)$ is of class $C^{1,1}$, since its Hessian is bounded outside the origin and its gradient is zero at the origin. As $\psi$ has mean zero and is invariant under quarter-turns, the quadratic projection of this term vanishes. The same is true of the radial term $\ell|y|^{2}/(2n)$, and we conclude that $\mathcal QH=E$.
\end{proof}

Next, we have to estimate the error of this linearization. To this end, we set
\[
 q_0=\frac32,\qquad b_* = 1+\frac{1}{3\gamma},\qquad
 F(z)=\min\{z,z^{2}\}\quad(z\geq 0).
\]
Note that $b_*\delta<\mu$. Both powers in $F$ are needed in the proof of the following lemma. It would not be sufficient to use the simpler bound $F(z)\leq z^{b_*}$, since for $D_{y''}H\ne0$ this leads to an integral that diverges logarithmically at the axis.
\begin{lemma}\label{lem:model}
For $H$ as in Lemma~\ref{lem:correct} and $\sigma>0$, set $V=U+\sigma H$ and
$\mathcal R=\mathcal N(V)-\mathcal N(U)-\sigma L_CH$. Then
\begin{equation}\label{eq:corrected-model}
 \|\mathcal R\|_{L^{q_0}(\mathsf g_n)}\leq K R\Bigl(\frac{\sigma|E|}{R}\Bigr)^{b_*}.
\end{equation}
The same estimate holds with $K_n$ in $L^{q_0}(B_4^{2},\dd y')$, uniformly for $|y''|\leq4$. Here $B_t^{2}$ denotes the disk of radius $t$ about the origin in $\operatorname{im}C$.
\end{lemma}
\begin{proof}
If $E=0$, there is nothing to prove. Let $E\ne0$, and set $\varepsilon=\sigma|E|/R$ and $m=|(B+\ell I_{n-2}/n)y''|/|E|$. By Lemma~\ref{lem:correct} and \eqref{eq:guniv-planar}, the ratio $|\sigma DH|/|DU|$ is at most $v:=K\varepsilon(\rho^{\delta}+m\rho^{-\gamma})$. The two terms, which come from $D_{y'}H$ and $D_{y''}H$, will be called the planar and the axial increment, respectively. Moreover, a direct differentiation shows that $\|D^{j} S(z)\|_{\rm op}\leq K|z|^{-j}$ for $j=1,2$. Applying Taylor's formula where $|\sigma DH|\leq|DU|/2$ and the trivial bound $|S|\leq1$ elsewhere, we obtain
\[
 |\mathcal R|\leq KR\bigl(\rho^{-\delta}F(v)+\varepsilon\min\{1,v\}\bigr).
\]
The inequality $F(x+y)\leq 4(F(x)+F(y))$ allows us to treat the two increments in $F(v)$ separately. For the planar increment, we use $F(x)\leq x^{b_*}$, and in the last term of the bound for $|\mathcal R|$, we use $\min\{1,v\}\leq v^{b_*-1}$. This leads to powers of $\rho$ with the exponents $(b_*-1)\delta$ and $-\gamma(b_*-1)=-1/3$, and both of them are admissible in $L^{q_0}$. For the axial increment, we omit the Gaussian radial factor, split the integral at $\rho=z^{1/\gamma}$, and obtain
\[
 \int_0^{\infty} \rho^{1-q_0\delta}F(z\rho^{-\gamma})^{q_0}\dd\rho
 =\Bigl(2+\frac{2}{2-3\delta}\Bigr) z^{q_0 b_*}.
\]
Here we have written $z=K\varepsilon m$. The integral in $y''$ can then be estimated by the Gaussian moments of $m$ up to order three. Diagonalizing the covariance and applying the triangle inequality in $L^{3/2}$ to $m^{2}$, we see that these moments are bounded by a numerical constant, since $|B+\ell I_{n-2}/n|\leq K|E|$ in the Hilbert--Schmidt norm. For the local estimate, we only need to use $m\leq K|y''|$ and to integrate over the planar disk.
\end{proof}

\begin{proof}[Proof of Theorem~\ref{thm:tangent}]
The normalization, the constant $\eta$, and the function $T=\min\{D,\eta R\}$ are the same as in the proof of Theorem~\ref{thm}, but now we have $a=Dh(0)=0$. We write $r=e^{t}$ with $t\leq t_0=\log(1/32)$. Making the constant $c>0$ in \eqref{eq:gauss-integrated-drift} smaller if necessary, we may assume that $\nu=cd\leq\delta$. Since $\Gamma=0$, we can integrate the inequality for $T$ backwards from $t_0$ and get $T(t)\leq K_ne^{\nu t}$. The same bound holds for $D$, since $D=T$ if $D\leq\eta R$, and $D\leq\sqrt{2n}\,R=\sqrt{2n}\,T/\eta$ if $D>\eta R$. If we apply \eqref{eq:near-uniform-evolution} on $D\leq\eta R$ for $R>0$ and \eqref{eq:gu-far-error} elsewhere, including at $A=0$, then we obtain
\[
 |A'|\leq K_n(dD+e^{\mu t}).
\]
Here we have used the bound $|\mathcal QN_A|\leq KR$ from \eqref{eq:gu-quadratic-test}. Since $D(t)\to0$ and $\cone$ is closed, we obtain by integration a matrix $C_\infty\in\cone$ with
\begin{equation}\label{eq:first-limit}
 |A(t)-C_\infty|+D(t)\leq K_ne^{\nu t},\qquad M: =|C_\infty|\leq K_n .
\end{equation}
Here the factor $d$ in the derivative bound compensates for $1/\nu$ upon integration. It will be shown that the rescalings converge to $U=U_{C_\infty}$.

\smallskip\noindent\emph{Comparison.}
The function $u_{t+s}$ is compared with the sum of a planar solution and the function from Lemma~\ref{lem:correct}. Let $C,E$ be a pair as in that lemma, and write $R=|C|$ and $H=H(C,E)$. We set
\[
 V_s=U_C+b(s)H\qquad\text{and}\qquad W_s=u_{t+s}-V_s .
\]
Since $\mathcal QU_C=C$ and $\mathcal QH=E$, we have $\int\kappa(s)\mathcal QW_s\,\dd s=A(t)-C-E$. By homogeneity, $W_s(y)=e^{-ks}W_0(e^{s}y)$, and hence $(\partial_s+\mathcal L+k)W_s=\Delta W_s$. The $X_{q_0}$ and $X_2$ norms of $W$ are finite by \eqref{eq:guniv-planar}, $\delta<\mu$, and the estimates following \eqref{eq:univ-annular-tail}. Let $\mathcal R_s$ denote the remainder in Lemma~\ref{lem:model} for $\sigma=b(s)$. Then
\begin{align}
 \Delta W_s&=-dS(Du_{t+s}):D^{2}W_s-dG_s+\Psi_{t+s},\label{eq:corrected-w}\\
 G_s&=\big(S(Du_{t+s})-S(DV_s)\big):D^{2}V_s+\mathcal R_s .\notag
\end{align}
Indeed, $\Delta V_s=-d(\mathcal N(U_C)+b(s)L_CH)$. If $b(s)|E|\rho^{\delta}\leq c_0R$ for a sufficiently small $c_0$, the planar gradient of $V_s$ has length at least $c_1R\rho^{\gamma}$ and $|D^{2}V_s|\leq KR\rho^{-\delta}$. Hence $|G_s-\mathcal R_s|\leq K|DW_s|/\rho$. On the complementary set, we have
\[
 |G_s-\mathcal R_s|\leq Kb(s)|E|
 \leq KR\Bigl(\frac{b(s)|E|}{R}\Bigr)^{b_*}\rho^{(b_*-1)\delta}.
\]
Combining these bounds with \eqref{eq:near-hardy} and \eqref{eq:corrected-model} and using $b_*\delta<\mu$, we obtain $\|G\|_{q_0,w}\leq K\|W\|_{X_{q_0}}+KR(|E|/R)^{b_*}$. We use this bound in the estimate that Lemma~\ref{lem:univ-gauss-inverse} gives for \eqref{eq:corrected-w}. The term $Kd\|W\|_{X_{q_0}}$ can be absorbed, and we arrive at
\begin{equation}\label{eq:correction-est}
 \|W\|_{X_{q_0}}+\|G\|_{q_0,w}
 \leq K\biggl(|A(t)-C-E|+R\Bigl(\frac{|E|}{R}\Bigr)^{b_*}\biggr)+K_ne^{\mu t}.
\end{equation}

From this estimate, we derive an evolution inequality in which, in contrast to \eqref{eq:near-uniform-evolution}, the coefficient of $D$ tends to zero with $D/R$. If $R(t)>0$, we choose $C=C(t)$ as a nearest point to $A(t)$ in the cone and $E=E(t)=A(t)-C(t)$, and then we have $|E|=D$, while the term $|A(t)-C-E|$ in \eqref{eq:correction-est} vanishes. Homogeneity and Gaussian integration by parts give $\mathcal Q\Delta U_C=-\delta C$ and $\mathcal Q\Delta H=0$, and therefore
\[
 A'(t)-\delta E=\int\kappa(s)\mathcal Q\Delta W_s\,\dd s .
\]
Estimating the right-hand side by \eqref{eq:gu-quadratic-test}, \eqref{eq:corrected-w}, and \eqref{eq:correction-est}, we conclude that
\begin{equation}\label{eq:corrected-drift}
 |A'-\delta E|\leq KdD(D/R)^{b_*-1}+K_ne^{\mu t}.
\end{equation}

\smallskip\noindent\emph{Decay near a nonzero limit.}
Suppose that $M>0$. We first determine the scales at which $A(t)$ is already close to $C_\infty$. Let $L_n$ be sufficiently large, and define $\tau\leq t_0$ by $M=L_ne^{\nu\tau}$. Then \eqref{eq:first-limit} implies that, for $t\leq\tau$, we have $|A-C_\infty|\leq M/20$, $M/2\leq R\leq2M$, and $D/R\leq K_ne^{\nu(t-\tau)}$. In this neighborhood of $C_\infty$, the nearest point $C=\pi(A)$ is unique and the map $\pi$ is smooth, and the two extreme eigenvalues are separated from the remaining spectrum by at least $M/2$. Consequently, the derivatives of their spectral projections have norm at most $K/M$, giving a uniform bound for the derivative of $\pi$ in \eqref{eq:guniv-cone}. Since $\pi(C+(1+s)E)=C$ for small $s$, we also have $D\pi(A)[E]=0$. Hence \eqref{eq:corrected-drift} yields
\[
 |C'|+|E'-\delta E|\leq g(t)|E|+K_ne^{\mu t},\qquad
 g(t)=Kd(D/R)^{b_*-1}.
\]
Since $d/\nu=1/c$, we have $\int_{-\infty}^{\tau} g(t)\,\dd t\leq K_n$. Let $z=e^{\delta(t-\tau)}$. As $D(\tau)\leq K_nM$ and
$\int_{-\infty}^{\tau} e^{\mu t}/z\,\dd t=e^{\mu\tau}/(\mu-\delta)\leq KM$, Gronwall's inequality, applied backwards to $E/z$, gives $|E|\leq K_nMz$.
If we insert this bound into the preceding differential inequality, then we get
\[
 |C'|+z|(E/z)'|\leq K_n(dMz^{b_*}+e^{\mu t}).
\]
In particular, $(E/z)'$ is integrable at $-\infty$, and the limit $E_0=\lim_{t\to-\infty}E(t)/z$ exists. Integrating both derivatives from $-\infty$, we obtain
\begin{equation}\label{eq:normal-limit}
 |E_0|\leq K_nM,\qquad
 |C-C_\infty|+|E-zE_0|\leq K_nMz^{b_*}.
\end{equation}
Here we have used that $d/((b_*-1)\delta)$ is bounded and that
\[
 e^{\mu t}=e^{\mu\tau}e^{\mu(t-\tau)}\leq Mz^{b_*},\qquad t\leq\tau .
\]
The last inequality follows from $e^{\mu\tau}\leq e^{\nu\tau}=M/L_n$ and $b_*\delta<\mu$, and for the same reason the terms $K_ne^{\mu t}$ below can be absorbed. Moreover, by the continuity of the spectral projections, $E_0$ has the block form in Lemma~\ref{lem:correct} relative to $C_\infty$.

It is therefore possible to apply \eqref{eq:correction-est} once more, with the pair $C_\infty,zE_0$ in place of $C(t),E(t)$. For this pair, \eqref{eq:normal-limit} gives $|A(t)-C_\infty-zE_0|\leq K_nMz^{b_*}$. With $H_0=b(0)H(C_\infty,E_0)$, the result is
\begin{equation}\label{eq:frozen}
 \begin{aligned}
 W_s&=u_{t+s}-U-ze^{\delta s}H_0,\\
 \|W\|_{X_{q_0}}+\|G\|_{q_0,w}&\leq K_nMz^{b_*}.
 \end{aligned}
\end{equation}
By the change of variables preceding \eqref{eq:gauss-mean-square}, we also have $\|W_0\|_{W^{2,q_0}(B_4)}\leq K_nMz^{b_*}$. On this ball, we have $u_t=h_{0,r}$, because $a=0$ and $\zeta=1$ on $B_{4r}$.

\smallskip\noindent\emph{The Hessian.}
Expanding $G_s$ in \eqref{eq:corrected-w} yields
\[
 G_s=\big(S(Du_{t+s})-S(DU)\big):D^{2}U
 +ze^{\delta s}\big(S(Du_{t+s}):D^{2}H_0-L_{C_\infty}H_0\big).
\]
Since $|D_{y'}H_0|\leq K_nM\rho$, we have $|G_s|\leq K_nM(\rho^{-\delta}+ze^{\delta s})$. The identity $2-2\delta=2\gamma$ gives
\[
 \int_{\rho<z^{1/\gamma}}|wG|^{2}\,\dd\mathsf g_n\,\dd s\leq K_nM^{2}z^{2}.
\]
On the complement, we have $|wG|\leq K_nMz^{-\delta/\gamma}$. It thus follows from \eqref{eq:frozen} that
\[
 \int_{\rho\geq z^{1/\gamma}}|wG|^{2}\,\dd\mathsf g_n\,\dd s
 \leq (K_nMz^{-\delta/\gamma})^{1/2}\|G\|_{q_0,w}^{3/2}
 \leq K_nM^{2}z^{2} ,
\]
since $3b_*/2-\delta/(2\gamma)=2$. We now apply Lemma~\ref{lem:univ-gauss-inverse} with $q=2$ to \eqref{eq:corrected-w} and absorb the term $Kd\|W\|_{X_2}$, which yields $\|W\|_{X_2}\leq K_nMz$, and by dilation and the bounds for $H_0$, we infer that $\|h_{0,r}-U\|_{W^{2,2}(B_2)}\leq K_nMz$.

\smallskip\noindent\emph{The gradient.}
We derive the estimate in $C^{1}(B_1)$ from estimates of local averages, because then only the two transverse variables contribute to the loss in the exponent. Here we take $q=q_0$ and recall that $\mu=3/4$. Given a compactly supported function $v\in W^{2,q}(\mathbb{R}^{n})$, we set $Z_s(y)=e^{-\mu s}v(x+e^{s}y)$ and claim that
\begin{equation}\label{eq:future}
 \|DZ\|_q+\|D^{2}Z\|_q\leq K\|\Delta Z\|_q
\end{equation}
uniformly in $x$ and $s_0$, where the norm is the unweighted product norm on $[s_0,\infty)\times(\mathbb{R}^{n},\mathsf g_n)$. As $(2-\mu)q<n$, it follows by a change of variables that these norms and $\|Z\|_q$ are finite. We denote by $P=I-P_0$ the projection that subtracts the spatial Gaussian mean. Since $P$ commutes with $\mathcal L$, we have $(\partial_s+\mathcal L+\mu)PZ=P\Delta Z$, and thus
\[
 PZ_s=-\int_0^{\infty} e^{\mu\sigma}T_\sigma P\Delta Z_{s+\sigma}\,\dd\sigma.
\]
The formula can be justified as in the proof of Lemma~\ref{lem:univ-gauss-inverse} by testing against Hermite polynomials, and here the integrability of $Z$ rules out the homogeneous solutions growing at $+\infty$. By hypercontractivity, we have $\|T_\sigma P\|_{q\to q}\leq Ke^{-\sigma}$, and therefore $\|PZ\|_q\leq K\|\Delta Z\|_q$. The derivatives are estimated as in the second part of the proof of Lemma~\ref{lem:univ-gauss-inverse}, applied to $PZ$ with right-hand side $P\Delta Z$, with weight one, and with $\mu$ instead of $k$. The argument differs only in the localization in time, since we are now working on a half-line. For every integer $j\geq0$, we take a smooth cutoff function on $[s_0+j,s_0+j+2]$ that is equal to one on the first half of this interval and vanishes near its right endpoint. After time reversal, the localized function then has zero initial data, and since the norms of its derivatives are finite, it takes values in the domain of the generator at almost every time. As the intervals have bounded overlap, we obtain \eqref{eq:future} by summing over $j$.

Let us apply \eqref{eq:future} to a localization of the function $v_0=W_0$ in \eqref{eq:frozen}. We first assume that $z\leq c_n$, where $c_n$ is so small that $b(0)z|E_0|\rho^{\delta}\leq c_0M$ on $B_4$. The error $\Psi_t$ is zero on $B_4$ because $4r\leq1/8$. From the comparison at $s=0$ and the disk estimate in Lemma~\ref{lem:model}, we therefore obtain
\begin{align*}
 |\Delta v_0|&\leq d|D^{2}v_0|+Kd|Dv_0|/\rho+d|\mathcal R_0|
 \qquad\text{in }B_4,\\
 \sup_{|y''|\leq3}\|\mathcal R_0(\cdot,y'')\|_{L^{q}(B_3^{2})}&\leq K_nMz^{b_*}.
\end{align*}
Let $v=\zeta_1v_0$ with a smooth cutoff function $\zeta_1$ supported in $B_3$ and equal to one on $B_2$. For $x\in B_1$ and $0<r_1\leq1$, we consider \eqref{eq:future} with $s_0=\log r_1$. There are three contributions to the right-hand side. The first of them arises from the derivative terms on the set where $x+e^{s}y\in B_2$. After rescaling, the singular term takes the form $|DZ_s|/|y'+e^{-s}x'|$, to which \eqref{eq:near-hardy} applies with pole $-e^{-s}x'$, and both derivative terms can be absorbed, provided that $d_*$ is smaller than an absolute constant. The second contribution is that of the annulus $B_3\setminus B_2$, for which \eqref{eq:frozen} and dilation give $\|\Delta v\|_{L^{q}(B_3\setminus B_2)}\leq K_nMz^{b_*}$. If $s<0$, then the Gaussian density gives an additional factor $\exp(-c e^{-2s})$, and if $s>0$, then we have the scale factor $e^{(2-\mu-n/q)s}$. The contribution of the annulus is therefore at most $K_nMz^{b_*}$.

The third contribution arises from $\mathcal R_0$. For $s\leq0$, we rescale the two planar variables only, estimate their Gaussian density by its maximum, and integrate in the remaining variables against their probability law. Thus the $L^{q}(\mathsf g_n)$ norm of $\mathcal R_0(x+e^{s}y)$ on the set where $x+e^{s}y\in B_2$ is at most $K_nMz^{b_*}e^{-2s/q}$. If $s>0$, then all variables are rescaled as above. Putting these estimates together, we get
\[
 \|DZ\|_q\leq K_nMz^{b_*}
 \left[1+\left(\int_{\log r_1}^{0} e^{(2q-q\mu-2)s}\,\dd s\right)^{\frac1q}\right]
 \leq K_nMz^{b_*}r_1^{-\frac1{12}}.
\]
On the left-hand side, we restrict ourselves to the times $\log r_1\leq s\leq\log r_1+1$. A change of variables on $B_{r_1}(x)$ then gives an additional factor $r_1^{\mu-1}$, and this leads to
\[
 \left(\frac1{|B_{r_1}|}\int_{B_{r_1}(x)}|Dv_0|^{q}\right)^{\frac1q}
 \leq K_nMz^{b_*}r_1^{-\frac13}.
\]
To pass from this average to a pointwise bound, we need the H\"older continuity of $Dv_0$. For $t\leq\tau$, we have $M_2(h_{0,r};B_4)\leq K_n(|A(t)|+e^{\mu t})\leq K_nM$ by \eqref{eq:gu-rough} and dilation. Applying Theorem~\ref{thm} to $h_{0,r}$ and to $U$ and using the Hessian bound for $H_0$, we obtain $[Dv_0]_{C^{0,\gamma}(B_2)}\leq K_nM$. With the choice $r_1=z^{1/\gamma}$, it follows that
\[
 |Dv_0(x)|\leq K_nM\bigl(z^{b_*}r_1^{-\frac13}+r_1^{\gamma}\bigr)\leq K_nMz.
\]
If $c_n<z\leq1$, then the same bound is immediate from $Dv_0(0)=0$ and the H\"older estimate for $Dv_0$. As $v_0(0)=0$, the function $v_0$ itself also satisfies this bound, and the desired estimate in $C^{1}(B_1)$ follows by adding $zH_0$.

\smallskip\noindent\emph{Uniform estimates and scaling.}
We have proved so far that both errors are bounded by $K_nMz=K_nMe^{-\delta\tau}r^{\delta}$ if $M>0$ and $t\leq\tau$. Under our normalization, this is precisely \eqref{eq:tangent-fast}. In the proof of Theorem~\ref{thm:critical-set}, we shall also need to know how the constant and the range of $r$ depend on $M$. From the definition of $\tau$, we see that
\[
 Me^{-\delta\tau}=L_n^{\frac{\delta}{\nu}}M^{1-\frac{\delta}{\nu}}\qquad\text{and}\qquad
 e^{\tau}=\Bigl(\frac{M}{L_n}\Bigr)^{\frac1\nu}.
\]
As $\nu\leq\delta$, a positive lower bound for $M$ gives control of both the constant and the range $r\leq e^{\tau}$ in this estimate. Moreover, we have $Mz\leq L_ne^{\nu t}$, and this proves \eqref{eq:tangent} for $t\leq\tau$. If $\tau\leq t\leq t_0$, or if $M=0$ and $t\leq t_0$ is arbitrary, then \eqref{eq:first-limit} gives $M+|A(t)|\leq K_ne^{\nu t}$, and by \eqref{eq:gu-rough} and dilation, we obtain $\|h_{0,r}\|_{W^{2,2}(B_4)}\leq K_ne^{\nu t}$. The gradient on $B_1$ can then be estimated by Lemma~\ref{lem:univ-coarse}, and $U$ satisfies the same bounds by \eqref{eq:guniv-planar}. Hence \eqref{eq:tangent} holds for these $t$ by the triangle inequality, and in the case $M=0$, the gradient bound gives \eqref{eq:tangent-zero} as well. For $1/32\leq r\leq1/8$, we finally apply Lemma~\ref{lem:univ-coarse} on a finite covering of $B_{2r}\subset B_{1/4}$ and obtain \eqref{eq:tangent} and, if $M=0$, also \eqref{eq:tangent-zero}.

Let us now remove the normalization. We set $m_s=M_2(h;B_s(x_0))$. If $m_s>0$, then we can apply the normalized estimates to the function $\bar h(y)=(h(x_0+sy)-h(x_0))/(s m_s)$. The identity $h_{x_0,r}=s^{-\gamma}m_s \bar h_{0,r/s}$ then yields the estimates of the theorem, where $U$ is the limit for $\bar h$ multiplied by $s^{-\gamma}m_s$. For $U\ne0$, we fix one such $s$ and obtain \eqref{eq:tangent-fast}. Here the quantity $M$ for $\bar h$ equals $s^{\gamma}|\mathcal QU|/m_s$. For fixed $s$, the constant and the range of $r$ in \eqref{eq:tangent-fast} are therefore uniform as long as we have an upper bound for $m_s$ and a positive lower bound for $|\mathcal QU|$. The limit does not depend on $s$ by uniqueness on $B_1$ and homogeneity. If $m_s=0$, then the rescalings vanish on $B_2$ for $r\leq s/8$.

This proves the convergence in $W^{2,2}(B_2)$ and $C^{1}(B_1)$. In view of the identity $h_{x_0,r}(Ny)=N^{k}h_{x_0,Nr}(y)$, the rescalings also converge in $W^{2,2}(B_{2N})$ and $C^{1}(B_N)$ for every $N\geq1$, and by interpolation with the uniform local $C^{1,\gamma}$ bound of Theorem~\ref{thm} we obtain the convergence in $C^{1,\alpha}_{\loc}$ for every $0<\alpha<\gamma$.
\end{proof}

\smallskip\noindent\emph{The planar case.}
Here we prove the planar rates stated in Section~\ref{sec:intro}. Let $n=2$ and $Dh(x_0)=0$, where we assume, as in the preceding proof, that $x_0=0$ and $M_2(h;B_1)=1$. In this dimension, every matrix in $\Sym$ belongs to $\cone$, and thus $D$ is identically zero. Using \eqref{eq:near-uniform-evolution} for $A\ne0$ and \eqref{eq:gu-far-error} for $A=0$, we obtain $|A'|\leq K_2e^{\mu t}$, and an integration gives $|A-C_\infty|\leq K_2r^{\mu}$. In the case $C_\infty=0$, the limit is zero, and \eqref{eq:gu-rough} gives the same rate in $X_2$. By dilation and Lemma~\ref{lem:univ-coarse}, the decay exponent of the gradient then improves by $\mu=3/4$. Now let $C_\infty\ne0$. We write $U=U_{C_\infty}$ and use \eqref{eq:correction-est} with $C=C_\infty$ and $E=0$. With this choice, we have $W_s=u_{t+s}-U$ and
\[
 \|W\|_{X_{3/2}}+\|G\|_{3/2,w}\leq K_2r^{\mu},\qquad
 |G_s|\leq K_2\rho^{-\delta}.
\]
By dilation, the first bound gives the rate $r^{3/4}$ in $W^{2,3/2}(B_2)$. For the rate in $W^{2,2}(B_2)$, we first observe that $\|G\|_{6,w}\leq K_2$ by the second bound and $6\delta<2$, and by interpolation between the two bounds for $G$, we then obtain $\|G\|_{2,w}\leq K_2r^{2\mu/3}=K_2r^{1/2}$. Applying Lemma~\ref{lem:univ-gauss-inverse} with $q=2$ to \eqref{eq:corrected-w} and absorbing as above, we get the same rate in $X_2$ and, by dilation, also in $W^{2,2}(B_2)$. Finally, we have to estimate the gradient. Dilation and the embedding $W^{1,3/2}(B_2)\hookrightarrow L^{6}(B_2)$ give $\|DW_0\|_{L^{6}(B_2)}\leq K_2r^{\mu}$. For $x\in B_1$, we compare $DW_0(x)$ with its average over the ball of radius $r^{\mu/(\gamma+1/3)}$ centered at $x$. By the uniform $\gamma$-H\"older bound, the $C^{1}(B_1)$ error is then at most a multiple of $r^{\mu\gamma/(\gamma+1/3)}$, and hence at most $K_2r^{1/2}$. The range $1/32\leq r\leq1/8$ and general radii $s$ are treated as in the proof of Theorem~\ref{thm:tangent}.

\begin{proof}[Proof of Theorem~\ref{thm:critical-set}]
Set $C_x=\mathcal Q U^{x}$ for $x\in Z$. We know from the proof of Theorem~\ref{thm:tangent} that $U^{x}=U_{C_x}$. We first show that the compatibility conditions in Whitney's extension theorem hold on every compact subset of $Z$ on which the rate of convergence is uniform. With the rate in \eqref{eq:tangent}, this implies that $x\mapsto C_x$ is continuous, and near a point of $Z_*$ the better rate in \eqref{eq:tangent-fast} is available.

Let $Z'\subset Z$ be a compact set on which $C_x$ is bounded, and assume that there are $0<\sigma<1$ and $r_0>0$ such that
\begin{equation}\label{eq:uniform-rate}
 \|h_{x,r}-U^{x}\|_{W^{2,2}(B_2)}\leq K'r^{\sigma}\qquad\text{for all }x\in Z'\text{ and }0<r\leq r_0 .
\end{equation}
By $K'$ we denote constants that may depend on $Z'$, $h$, $n$, $p$, $\sigma$, and $r_0$, but not on the individual points of $Z'$. We shall prove that, for all $x,y\in Z'$,
\begin{equation}\label{eq:whitney}
 |C_x-C_y|\leq K'|x-y|^{\sigma}\qquad\text{and}\qquad
 |C_x(y-x)|\leq K'|x-y|^{1+\sigma}.
\end{equation}

By averaging, we can recover the matrix $C_x$ from $U^{x}$. Let $\phi$ be a smooth, nonnegative radial function with support in $B_{1/2}$ and integral one. The gradient $DU^{x}$ is an odd function, and the Hessian satisfies
\[
 \int\phi D^{2}U^{x}=b_\phi C_x,\qquad
 b_\phi=\frac{\int\phi(y)|y|^{-\delta}\,\dd y}{\mathbb E|G|^{-\delta}}>0 .
\]
Indeed, the trace of $\mathbb E D^{2}U^{x}(G)$ vanishes by the quarter-turn symmetry, so this matrix equals $C_x$ by Gaussian integration by parts, and since $D^{2}U^{x}$ is homogeneous of degree $-\delta$, the formula follows by integration in polar coordinates.

Let $x,y\in Z'$ be distinct. We set $r=|x-y|/\varepsilon$ and $\xi=(y-x)/r$, where $0<\varepsilon\leq1/4$ will be fixed below. If $r>r_0$, then \eqref{eq:whitney} follows from the boundedness of $C_x$ on $Z'$. We may therefore assume that $r\leq r_0$. Observe that $|\xi|=\varepsilon$ and $Dh_{x,r}(\cdot+\xi)=Dh_{y,r}$. Hence \eqref{eq:uniform-rate} yields
\[
 \|DU^{x}(\cdot+\xi)-DU^{y}\|_{W^{1,2}(B_1)}\leq K'r^{\sigma} .
\]
Let $\Pi_x$ denote the orthogonal projection onto $\operatorname{im} C_x$. The function $F_x(\xi)=\int\phi(u)DU^{x}(u+\xi)\,\dd u$ depends only on $\Pi_x \xi$, and we have $F_x(0)=0$ and $DF_x(0)=b_\phi C_x$. We move two derivatives onto $\phi$ and use \eqref{eq:guniv-planar} to obtain $|D^{2}F_x|\leq K_\phi|C_x|$ on $B_{1/4}$, where the constant $K_\phi$ is determined by $n$ and $\phi$. If $C_x\ne0$, then the two nonzero singular values of $C_x$ are equal to $|C_x|/\sqrt2$, and for $b_\phi$ we have a positive lower bound depending only on $n$. Taylor's formula then allows us to choose $\varepsilon$, depending only on $n$ and $\phi$, in such a way that $|C_x||\Pi_x\xi|\leq K'|F_x(\xi)|$. Since $DU^{y}$ is odd, its integral against $\phi$ is zero, and we obtain
\[
 |C_x||\Pi_x \xi|\leq K'|F_x(\xi)|\leq K'r^{\sigma} .
\]
For $C_x=0$, this estimate is trivial. Next, we integrate the difference of the Hessians against $\phi$ and get $|DF_x(\xi)-b_\phi C_y|\leq K'r^{\sigma}$. On the other hand, since $F_x$ depends only on $\Pi_x\xi$, the bound for $D^{2}F_x$ implies that $DF_x(\xi)$ and $b_\phi C_x$ differ by at most $K'|C_x||\Pi_x\xi|\leq K'r^{\sigma}$. We have thus shown the first estimate in \eqref{eq:whitney}, and the second one follows from the identity $C_x(y-x)=rC_x\Pi_x\xi$.

We now choose $Z'$ to be the intersection of $Z$ with a closed ball compactly contained in $\Omega$. From \eqref{eq:tangent} with a common outer radius, we get a uniform bound for $C_x$ as well as \eqref{eq:uniform-rate} with $\sigma=\nu$. Hence the map $x\mapsto C_x$ is continuous on $Z'$ by \eqref{eq:whitney}. As the ball was arbitrary, we conclude that $Z_*$ is relatively open in $Z$.

Next, let $x_0\in Z_*$. By continuity, we can find a closed ball $B$ with center $x_0$, compactly contained in $\Omega$, such that $|C_x|\geq|C_{x_0}|/2$ for all $x\in Z\cap B$. As noted at the end of the proof of Theorem~\ref{thm:tangent}, the constant and the range of $r$ in \eqref{eq:tangent-fast} are then uniform on $Z\cap B$ for a common outer radius. Hence \eqref{eq:uniform-rate} holds for $Z'=Z\cap B$ and $\sigma=1-\gamma$. The resulting estimates \eqref{eq:whitney} are precisely the compatibility conditions for the zero map and the prescribed derivative $C_x$. By Whitney's extension theorem \cite[Chapter~VI, Theorem~4]{Stein70}, there exists a $C^{1,1-\gamma}$ map into $\mathbb{R}^{n}$ that vanishes on $Z\cap B$ and has derivative $C_x$ at every $x\in Z\cap B$. The matrix $C_{x_0}$ has rank two, so two components of this map have linearly independent differentials at $x_0$. By the implicit function theorem, the common zero set of these two components is the required submanifold near $x_0$. To obtain the dimension bound, we cover $Z_*$ by countably many neighborhoods of this kind.
\end{proof}

\begin{proof}[Proof of Corollary~\ref{cor:global}]
By Caccioppoli's inequality and the growth hypothesis, we have
\[
 M_2(h;B_s(x_0))\leq M_p(h;B_s(x_0))
 \leq \frac{K_n}{s}\sup_{B_{2s}(x_0)}|h-h(x_0)|
 =o(s^{\gamma+cd}).
\]
We fix $r>0$ and apply \eqref{eq:tangent} on $B_s(x_0)$ for $s\geq8r$. This shows that $\|h_{x_0,r}-U\|_{W^{2,2}(B_2)}$ is at most $K_n r^{cd}s^{-\gamma-cd}M_2(h;B_s(x_0))$, which tends to zero as $s\to\infty$. Hence $h_{x_0,r}=U$ on $B_2$ for every $r>0$. Since $U$ is $k$-homogeneous, it follows that $h(x_0+x)=h(x_0)+U(x)$ for every $x\in\mathbb{R}^{n}$.
\end{proof}

\section{\bf The natural gradient and the planar endpoint}\label{sec:natural}

The power $|Dh|^{\tau-1}Dh$ gives the natural gradient for $\tau=p/2$ and the flux for $\tau=p-1$. For the natural gradient, we bound the derivative terms by $K\ex(h;B)$. In the plane, conjugacy turns the flux and natural gradient estimates into Theorem~\ref{thm:dual} and Corollary~\ref{cor:planar-dual}, respectively.

Fix $n\geq2$, $p>2$, and $0<\alpha<1$. Lemma~\ref{lem:power} and Proposition~\ref{prop:transfer} are based on the hypothesis that, for some constant $K_0$, every scalar $p$-harmonic function satisfies
\begin{equation}\label{eq:hyp}
 r^{\alpha}[Dh]_{C^{0,\alpha}(\frac12B)}\leq K_0 M_p(h;B)
\end{equation}
on every interior ball $B=B_r(x_0)$. In this section, the dependence of the constants $K$ is stated in each result. For $\tau>1$, set
$\mathcal T_\tau(z)=|z|^{\tau-1}z$. For $t>1$, define $\mathcal A_t(z)=|z|^{t-2}z$ when $z\ne0$ and set $\mathcal A_t(0)=0$. Then $\mathcal A_p(Dh)$ is the flux of $h$. We begin with an estimate for $\mathcal T_\tau(Dh)$ and its derivative.

\begin{lemma}\label{lem:power}
Assume \eqref{eq:hyp}, suppose $0<\sigma=\tau\alpha-1<1$, and let $h$ solve \eqref{eq:pharm}.
Then $W=\mathcal T_\tau(Dh)$ belongs to $C^{1,\sigma}_{\loc}(\Omega;\mathbb{R}^{n})$ and satisfies
$DW=0$ on $\{Dh=0\}$. Moreover, for every $B=B_r(x_0)\Subset\Omega$,
\begin{equation}\label{eq:power}
 \|W\|_{L^{\infty}(\frac12B)}+r\|DW\|_{L^{\infty}(\frac12B)}
       +r^{1+\sigma}[DW]_{C^{0,\sigma}(\frac12B)}
 \leq K M_p(h;B)^{\tau} .
\end{equation}
The constant $K$ depends only on $n,p,\alpha,\tau$, and $K_0$. If $2<p\leq3$,
$\alpha\geq1/2$, and $1<\tau\leq2$, it depends only on $n$ and $K_0$.
\end{lemma}
\begin{proof}
If $M_p(h;B)=0$, the estimate is immediate, so let $M_p(h;B)>0$. If we replace $h$ by
\[
              \frac{h(x_0+r\,\cdot)-h(x_0)}{rM_p(h;B)},
\]
then $W$ is divided by $M_p(h;B)^{\tau}$. We may therefore assume $B=B_1$ and $M_p(h;B_1)=1$, and we write $G=Dh$. We bound the H\"older seminorm of $G$ by \eqref{eq:hyp} on a finite covering and its supremum by comparison with averages, which gives
\begin{equation}\label{eq:G}
             \|G\|_{C^{0,\alpha}(B_{7/8})}\leq K.
\end{equation}

Let $x$ be a zero of $G$ in $B_{3/4}$. By \eqref{eq:G}, we have
\[
         |W(y)-W(x)|=|G(y)|^{\tau}\leq K|y-x|^{1+\sigma}
         \qquad (y\in B_{7/8}).
\]
Hence $W$ is differentiable at $x$, and $DW(x)=0$.

Next, let $x\in B_{3/4}$ be a point with $m_x=|G(x)|>0$. We work on the ball around $x$ with radius
\[
                    r_x=c\,m_x^{\frac1\alpha},
\]
where $c>0$ is so small that $r_x\leq1/16$ and $|G-G(x)|\leq m_x/2$ on $B_{r_x}(x)$. By \eqref{eq:G}, we can take the same $c$ for all such points. The rescaled function
\[
             v(y)=\frac{h(x+r_xy)-h(x)}{r_xm_x}
\]
satisfies $1/2\leq|Dv|\leq3/2$ and $[Dv]_{C^{0,\alpha}(B_1)}\leq K$. As its gradient stays away from zero, $v$ is smooth by the interior regularity results in \cite[p.~208]{Lew77} and \cite[Section~4]{Lind17}, and we have
\[
             (I+(p-2)S(Dv)):D^{2}v=0.
\]
Let $\alpha_*=\min\{\alpha,1/2\}$. The coefficient matrix of this equation is uniformly elliptic with bounded $C^{0,\alpha_*}$ norm, and therefore $v$ is bounded in $C^{2,\alpha_*}(B_{3/4})$ by interior Schauder estimates. Differentiating the equation and applying the same estimates to each derivative of $v$, we also get a bound in $C^{3,\alpha_*}(B_{1/2})$. Now the first two derivatives of $\mathcal T_\tau$ are bounded on $1/2\leq|z|\leq3/2$, and $m_x^{\tau}=(r_x/c)^{1+\sigma}$. After scaling back, it follows from the chain rule that
\begin{equation}\label{eq:pointF}
  |DW|\leq K r_x^{\sigma}\qquad\text{and}\qquad |D^{2}W|\leq K r_x^{\sigma-1}
       \qquad\text{on } B_{r_x/2}(x).
\end{equation}

We next deduce a two-point estimate from \eqref{eq:pointF}. For this purpose, we set $r_x=0$ at each zero of $G$. Let $x,y\in B_{1/2}$ be distinct, let $s=|x-y|$, and assume that $r_x\geq r_y$. If $s\leq r_x/2$, then the second bound in \eqref{eq:pointF} yields
\[
 |DW(x)-DW(y)|\leq K s r_x^{\sigma-1}\leq K s^{\sigma}.
\]
If $s>r_x/2$, then the pointwise bounds at $x$ and $y$ give
\[
 |DW(x)-DW(y)|\leq K(r_x^{\sigma}+r_y^{\sigma})\leq 4K s^{\sigma}.
\]
Note that the latter estimate also covers critical points. We conclude that
\begin{equation}\label{eq:absolute}
 \|DW\|_{L^{\infty}(B_{1/2})}+[DW]_{C^{0,\sigma}(B_{1/2})}\leq K .
\end{equation}

Combining this estimate with $|W|=|G|^{\tau}$ and \eqref{eq:G}, we obtain
\eqref{eq:power} after scaling back. In the uniform range specified in the lemma, we may take $\alpha_*=1/2$ and choose $c$ in terms of $n$ and $K_0$ alone.
On the fixed annulus, the first two derivatives of $\mathcal T_\tau$ are bounded
uniformly in $\tau$, and the two-point estimate is uniform for
$0<\sigma<1$.
\end{proof}

For $W=V_p(Dh)$, we can bound the sum of the two derivative terms in \eqref{eq:power} by $K\ex(h;B)$. There is no such bound for $\|W\|_{L^{\infty}(\frac12B)}$, as can be seen from any nonconstant affine function $h$.

\begin{proposition}\label{prop:transfer}
Assume that \eqref{eq:hyp} holds and that $0<\sigma=p\alpha/2-1<1$, and let $h$ be a weak solution of \eqref{eq:pharm}.
Then $F=V_p(Dh)$ belongs to $C^{1,\sigma}_{\loc}(\Omega;\mathbb{R}^{n})$, and $DF=0$ on the set $\{Dh=0\}$. Moreover, for every ball $B=B_r(x_0)\Subset\Omega$, we have
\begin{equation}\label{eq:transfer}
 r\|DF\|_{L^{\infty}(\frac12B)}+r^{1+\sigma}[DF]_{C^{0,\sigma}(\frac12B)}
 \leq K\ex(h;B).
\end{equation}
The constant $K$ depends only on $n,p,\alpha$, and $K_0$. If $2<p\leq3$ and
$\alpha\geq1/2$, it depends only on $n$ and $K_0$.
\end{proposition}

\begin{proof}
Lemma~\ref{lem:power} with $\tau=p/2$ gives the regularity of $F$ and the identity $DF=0$ on $\{Dh=0\}$, so only \eqref{eq:transfer} remains to be shown. If $M_p(h;B)=0$, then $F=0$ on $B$, and \eqref{eq:transfer} is immediate. Otherwise, we may assume $B=B_1$ and $M_p(h;B_1)=1$ as in the proof of the lemma, and we set $G=Dh$ and $\alpha_*=\min\{\alpha,1/2\}$. We also write $\varepsilon=\ex(h;B_1)$ and $F_0=(F)_{B_1}$. Our normalization implies that
\[
                       |F_0|^{2}+\varepsilon^{2}=1.
\]
Let $\varepsilon_0>0$ be a small number, which will be fixed later. In the case $\varepsilon\geq \varepsilon_0$, we have the desired estimate with the right-hand side $K\varepsilon/\varepsilon_0$ by \eqref{eq:absolute}. We may therefore assume that $\varepsilon<\varepsilon_0$, which means that $F$ is close to a constant. Let us first prove that
\begin{equation}\label{eq:separated}
      |F_0|\geq\frac34\qquad\text{and}\qquad \sup_{B_{3/4}}|F-F_0|\leq\frac14.
\end{equation}
The first inequality is clear from the preceding identity. For the second one, note that $F$ is uniformly bounded in $C^{0,\alpha_*}(B_{7/8})$ by \eqref{eq:G} and the local Lipschitz continuity of $V_p$. If the second inequality were false, then there would exist a ball of fixed positive radius in $B_{7/8}$ on which $|F-F_0|\geq1/8$. Since the excess is less than $\varepsilon_0$, this is impossible for sufficiently small $\varepsilon_0$.

It follows that $|G|$ is bounded from above and away from zero on $B_{3/4}$. We define $G_0=V_p^{-1}(F_0)$. The next step is to prove that $G-G_0$ is of order $\varepsilon$, first in $L^{2}$ and then in $C^{2}$. The map $V_p^{-1}$ is uniformly Lipschitz continuous on the ball with center $F_0$ and radius $1/4$, and therefore
\begin{equation}\label{eq:small}
                  \|G-G_0\|_{L^{2}(B_{3/4})}\leq K\varepsilon.
\end{equation}
To improve this estimate, we differentiate \eqref{eq:pharm} and find that the functions $w_i=\partial_i h-(G_0)_i$ satisfy
\[
             \div\big(D\mathcal A_p(G)Dw_i\big)=0\quad\text{in }B_{3/4}.
\]
The matrix $D\mathcal A_p(G)$ is uniformly elliptic and bounded on this ball. By the local boundedness estimate \cite[Theorem~8.17]{GT01} and \eqref{eq:small}, we get $\|G-G_0\|_{L^{\infty}(B_{2/3})}\leq K\varepsilon$. Let $w=h-h(0)-G_0\cdot x$. Then
\[
 \|w\|_{L^{\infty}(B_{2/3})}\leq K\varepsilon,\qquad
              (I+(p-2)S(G)):D^{2}w=0 \quad\text{in }B_{2/3}.
\]
We denote by $\Theta=I+(p-2)S(G)$ the coefficient matrix of this equation. By \eqref{eq:G} and \eqref{eq:separated}, its $C^{0,\alpha_*}$ norm on $B_{2/3}$ is bounded, and the interior Schauder estimate yields
\[
                \|w\|_{C^{2,\alpha_*}(B_{3/5})}\leq K\varepsilon .
\]
This estimate also improves the regularity of the coefficients. Indeed, $G=Dw+G_0$ stays away from zero, and thus $\|\Theta\|_{C^{1,\alpha_*}(B_{3/5})}\leq K$ independently of $\varepsilon$. We can therefore differentiate the equation $\Theta:D^{2}w=0$ and obtain
\[
          \Theta:D^{2}w_i=-(\partial_i\Theta):D^{2}w\qquad\text{in }B_{3/5}.
\]
Here the right-hand side has $C^{0,\alpha_*}(B_{3/5})$ norm at most $K\varepsilon$, and $\|w_i\|_{L^{\infty}(B_{3/5})}\leq K\varepsilon$. Applying the interior Schauder estimate once more, we get
\[
               \|G-G_0\|_{C^{2}(B_{1/2})}\leq K\varepsilon .
\]
By the chain rule and the inequality $\varepsilon^{2}\leq \varepsilon$, the function $F=V_p(G)$ satisfies
\[
 \|DF\|_{L^{\infty}(B_{1/2})}+\|D^{2}F\|_{L^{\infty}(B_{1/2})}\leq K\varepsilon,
\]
and this proves \eqref{eq:transfer} on the normalized ball. By scaling back, we obtain the general case.

Finally, let $2<p\leq3$ and $\alpha\geq1/2$. Then we have $\alpha_*=1/2$ and $1<\tau=p/2\leq3/2$, and $\varepsilon_0$ as well as all constants in the two cases $\varepsilon\geq \varepsilon_0$ and $\varepsilon<\varepsilon_0$ can be chosen to depend only on $n$ and $K_0$.
\end{proof}

\begin{proof}[Proof of Theorem~\ref{thm:natural}]
Theorem~\ref{thm} allows us to apply Proposition~\ref{prop:transfer} with $\alpha=\gamma$ and $K_0=K_n$. Since $p\leq3$ and $\gamma\geq1/2$, the constant in this proposition depends only on $n$, and we obtain \eqref{eq:relative}. Combined with the bound $\ex(h;B)\leq M_p(h;B)^{p/2}$, this gives $\beta_n(p)\geq\beta$.

To see that the exponent cannot be improved, we consider the function $U_C$ from Lemma~\ref{lem:guniv-planar} with $C\ne0$. The map $V_p(DU_C)$ is nonzero, and since it is homogeneous of degree $1+\beta$, it vanishes at the origin together with its derivative. Suppose that $V_p(DU_C)$ were of class $C^{1,\sigma}$ near the origin for some $\sigma>\beta$. Taylor's formula would then give $V_p(DU_C)=O(|x|^{1+\sigma})$, in contradiction to the homogeneity. This proves that $\beta_n(p)=\beta$, and since $\alpha_n(p)=\gamma(p)$ by Theorem~\ref{thm}, the remaining identity $\beta=p\alpha_n(p)/2-1$ follows as well.
\end{proof}

\begin{proof}[Proof of Theorem~\ref{thm:excess}]
Let $B=B_r(x_0)$ be fixed. Recall that the mean minimizes the squared $L^{2}$ distance to constants, so that this distance can only increase if $(F)_{\theta B}$ is replaced by another constant. For $0<\theta\leq1/2$, we take the constant $F(x_0)$ and deduce from \eqref{eq:relative} that
\[
 \ex(h;\theta B)\leq\sup_{\theta B}|F-F(x_0)|
 \leq\theta r\|DF\|_{L^{\infty}(\frac12B)}\leq K_n\theta\ex(h;B).
\]
For $\theta\geq1/2$, we take the constant $(F)_B$ instead and obtain
\[
 \ex(h;\theta B)\leq\theta^{-\frac n2}\ex(h;B)\leq 2^{1+\frac n2}\theta\ex(h;B).
\]

We now assume that $Dh(x_0)=0$, which implies that $F(x_0)=0$ and $DF(x_0)=0$. If $\theta\leq1/2$, then Taylor's formula and \eqref{eq:relative} give
\[
 M_p(h;\theta B)^{\frac p2}\leq\sup_{\theta B}|F|
       \leq K_n\theta^{1+\beta}\ex(h;B).
\]
For $1/2\leq\theta\leq1$, we need a bound for the mean of $F$ on the full ball in terms of the excess. We compare this mean with the mean on $\frac12B$ and use the preceding estimate with $\theta=1/2$ to obtain
\[
 |(F)_B|\leq |(F)_B-(F)_{\frac12B}|+|(F)_{\frac12B}|
       \leq 2^{\frac n2}\ex(h;B)+\sup_{\frac12B}|F|\leq K_n\ex(h;B).
\]
Consequently, we have $M_p(h;B)^{p/2}\leq K_n\ex(h;B)$, and thus \eqref{eq:critical} holds for these $\theta$, too.

We finally show that both powers are sharp. For the power $1+\beta$, we use the function $U_C$ with $C\ne0$ from the proof of Theorem~\ref{thm:natural}. Its homogeneity implies that
\[
  \ex(U_C;\theta B_1)=\theta^{1+\beta}\ex(U_C;B_1)\qquad\text{and}\qquad
 \ex(U_C;B_1)>0.
\]
For the linear rate, we determine the leading term of the excess on small balls. If $F$ is differentiable at a point $x_0$, then we have
\[
 \lim_{s\to0}\frac{\ex(h;B_s(x_0))}{s}
       =\frac{|DF(x_0)|}{\sqrt{n+2}}.
\]
To see this, we rescale to the unit ball and note that the linear term $DF(x_0)y$ has mean zero and mean square $|DF(x_0)|^{2}/(n+2)$ on $B_1$. We use this formula for $F=V_p(DU_C)$ at a point $x_0$ with $F(x_0)\ne0$. Then $DF(x_0)x_0=(1+\beta)F(x_0)\ne0$ by homogeneity. Thus the limit is positive, and the linear rate in \eqref{eq:linear} cannot be improved.
\end{proof}

\begin{proof}[Proof of Corollary~\ref{cor:asympt}]
Recall that $\gamma$ satisfies the equation $3(1+d)\gamma^{2}-(2+d)\gamma-1=0$. Inserting the expansion $\gamma=1+\gamma_1d+\gamma_2d^{2}+O(d^{3})$ and comparing the coefficients of $d$ and $d^{2}$, we obtain
\[
                              4\gamma_1+2=0,\qquad
               4\gamma_2+3\gamma_1^{2}+5\gamma_1=0 .
\]
Thus $\gamma_1=-1/2$ and $\gamma_2=7/16$. The linear terms in $d$ cancel in $\beta=(1+d/2)\gamma-1$, and the coefficient of $d^{2}$ equals $7/16-1/4=3/16$. Since $\gamma$ and $\beta$ are analytic near $d=0$ and the formulas for $\alpha_n(2+d)$ and $\beta_n(2+d)$ on $(0,d_*)$ are independent of $n$, the expansions hold uniformly in the dimension.
\end{proof}

We now come to Theorem~\ref{thm:dual}. We have seen in Section~\ref{sec:intro} that its proof requires an estimate for the flux $Z=\mathcal A_p(Dh)=|Dh|^{p-2}Dh$ of a scalar $p$-harmonic function $h$, and this estimate will be derived from Lemma~\ref{lem:power}. If $p>2$ is close to $2$, we set
\[
                  \lambda=(p-1)\gamma(p)-1.
\]
This number is positive because $\gamma(p)>2/p>1/(p-1)$, and we have $\lambda\to0$ as $p\searrow2$. Moreover, in the range of Theorem~\ref{thm}, the bounds $d_*\leq1/4$ and $\gamma<1$ imply that $p\leq3$ and $\lambda<1$. Since \eqref{eq:hyp} holds with $\alpha=\gamma(p)$ and $K_0=K_n$ by Theorem~\ref{thm}, we may apply Lemma~\ref{lem:power} with $\tau=p-1$ to obtain
\begin{equation}\label{eq:flux}
 \|Z\|_{L^{\infty}(\frac12B)}+r\|DZ\|_{L^{\infty}(\frac12B)}
  +r^{1+\lambda}[DZ]_{C^{0,\lambda}(\frac12B)}
      \leq K_n M_p(h;B)^{p-1}.
\end{equation}
The constant depends only on $n$ here, since the parameters lie in the range in which the constant in the lemma is uniform. That the exponent $\lambda$ in \eqref{eq:flux} is optimal can be seen from the homogeneity of $\mathcal A_p(DU_C)$ for $C\ne0$.

\begin{proof}[Proof of Theorem~\ref{thm:dual}]
We denote by $p=q/(q-1)$ the conjugate exponent. Since $\varepsilon_*=d_*/(1+d_*)$, the condition $2-\varepsilon_*<q<2$ is equivalent to $2<p<2+d_*$. We also have $(q-1)^{-1}=p-1$, and \eqref{eq:order} becomes
\[
 s(q)=1+\frac{p+\sqrt{p^{2}+12p-12}}6
     =1+(p-1)\gamma(p)=2+\lambda .
\]
Thus the exponent in \eqref{eq:dual} is the exponent $\lambda\in(0,1)$ in \eqref{eq:flux}.

We first bound $Dv$ in $L^{q}$. Let $0\leq\zeta\leq1$ be a cutoff function in $C^{\infty}_c(B_1)$ that equals one on $B_{3/4}$. If we test the equation for $v$ with $\zeta^{q} v$ and use H\"older's inequality, we get
\[
 \int_{B_1}\zeta^{q}|Dv|^{q}\,\dd x
 \leq q\left(\int_{B_1}\zeta^{q}|Dv|^{q}\,\dd x\right)^{\frac{q-1}{q}}
          \left(\int_{B_1}|v|^{q}|D\zeta|^{q}\,\dd x\right)^{\frac1q}.
\]
Hence $\|Dv\|_{L^{q}(B_{3/4})}\leq K\|v\|_{L^{q}(B_1)}$, where $K$ does not depend on $q$.

We next construct the conjugate function of $v$. Let $J(\xi_1,\xi_2)=(-\xi_2,\xi_1)$. As $v$ is $q$-harmonic, the field $J\mathcal A_q(Dv)$ is curl-free in the sense of distributions. Moreover, it belongs to $L^{p}(B_{3/4})$, and hence there exists a potential $h\in W^{1,p}(B_{3/4})$ such that
\[
                    Dh=J\mathcal A_q(Dv).
\]
The potential is obtained by mollifying the field in $B_1$, choosing potentials of mean zero on $B_{3/4}$, and passing to the limit by means of Poincar\'e's inequality. In comparison with the proof of \cite[Corollary~4.4]{MSTU26}, the roles of the conjugate exponents are interchanged in this construction. Since the maps $\mathcal A_p$ and $\mathcal A_q$ are inverse to each other and commute with rotations, we have
\begin{equation}\label{eq:conjugate}
               \mathcal A_p(Dh)=JDv\qquad\text{and}\qquad |Dh|^{p}=|Dv|^{q} .
\end{equation}
In particular, $\div\mathcal A_p(Dh)=\div(JDv)=0$ in distributions.

For $x\in B_{1/2}$, take $B=B_{1/8}(x)\subset B_{3/4}$. By \eqref{eq:conjugate}, the identity $(p-1)/p=1/q$, and the preceding estimate for $Dv$,
\[
 M_p(h;B)^{p-1}
     =\big((|Dv|^{q})_B\big)^{\frac1q}
     \leq |B|^{-\frac1q}\|Dv\|_{L^{q}(B_{3/4})}
     \leq K\|v\|_{L^{q}(B_1)} .
\]
Applying \eqref{eq:conjugate} in \eqref{eq:flux} now gives
\[
 \|Dv\|_{L^{\infty}(\frac12B)}+\|D^{2}v\|_{L^{\infty}(\frac12B)}
     +[D^{2}v]_{C^{0,\lambda}(\frac12B)}\leq K\|v\|_{L^{q}(B_1)} .
\]
To estimate the H\"older quotient of $D^{2}v$ at two points of $B_{1/2}$ whose distance is less than $1/16$, we choose the first point as the center of $B$. If the distance is at least $1/16$, then the supremum bound suffices, since $16^{\lambda}\leq16$. Finally, $\|v\|_{L^{\infty}(B_{1/2})}$ is controlled by the gradient bound and comparison with the mean $(v)_{B_{1/2}}$. This proves \eqref{eq:dual}.

We finally show that the exponent is sharp. For $C\ne0$, let $U$ be the restriction of the function $U_C$ from Lemma~\ref{lem:guniv-planar} to $\operatorname{im} C\simeq\mathbb{R}^{2}$. The conjugate function $v$ of $U$, which satisfies $Dv=J\mathcal A_p(DU)$ and $v(0)=0$, is $q$-harmonic, and its gradient is nonzero off the origin and homogeneous of degree $(p-1)\gamma(p)=1+\lambda$. Integrating along rays, we see that $v(tx)=t^{2+\lambda}v(x)$ for $t>0$. In particular, the quadratic Taylor polynomial of $v$ at the origin vanishes. If $D^{2}v$ were H\"older continuous near the origin with an exponent larger than $\lambda$, then $v(x)$ would be of smaller order than $|x|^{2+\lambda}$ as $x\to0$, which contradicts the homogeneity of $v$.
\end{proof}

In Proposition~\ref{prop:transfer}, the exponent $p$ need not be close to two. We only need that \eqref{eq:hyp} holds for some exponent $2/p<\alpha<4/p$. In the following corollary, we use the estimates in \cite{STU26,MWZ26} to verify this condition in two cases.

\begin{corollary}\label{cor:other}
There exist thresholds $p_\infty(n)>2$, $n\geq3$, with the following property. Let $h$ be a weak solution of \eqref{eq:pharm}, let $F=V_p(Dh)$, and suppose that either
\begin{enumerate}[label=\textup{(\roman*)},leftmargin=*,itemsep=2pt]
\item $n=2$, $p>2$, and $0<\sigma<\min\{1,p\gamma(p)/2-1\}$, or
\item $n\geq3$, $p\geq p_\infty(n)$, and $\sigma=1/2$.
\end{enumerate}
Then $F$ belongs to $C^{1,\sigma}_{\loc}(\Omega;\mathbb{R}^{n})$, and $DF=0$ on the set $\{Dh=0\}$. Moreover, for every ball $B=B_r(x_0)\Subset\Omega$, we have
\[
 r\|DF\|_{L^{\infty}(\frac12B)}+r^{1+\sigma}[DF]_{C^{0,\sigma}(\frac12B)}
       \leq K(n,p,\sigma)\ex(h;B).
\]
In both cases, $\ex(h;\theta B)\leq K(n,p)\theta\ex(h;B)$ for $0<\theta\leq1$.
\end{corollary}

\begin{proof}
First, suppose $n=2$ and $p>2$. For the given $\sigma$, set
\[
             \alpha=\frac{2(1+\sigma)}p .
\]
Then $2/p<\alpha<\gamma(p)$ and $p\alpha/2-1=\sigma$. After rescaling $B$ to the unit ball, we apply \cite[Corollary~1.2]{STU26} to $h-(h)_B$ and use Poincar\'e's inequality to obtain
\[
 r^{\alpha}[Dh]_{C^{0,\alpha}(\frac12B)}
 \leq \frac{K(p,\alpha)}r\big((|h-(h)_B|^{p})_B\big)^{\frac1p}
 \leq K(p,\alpha) M_p(h;B).
\]

Now, suppose $n\geq3$. Choose $p_\infty(n)>\max\{n,4\}$ large enough for \cite[Corollary~8.2]{MWZ26} to apply with parameter $3$ for all $p\geq p_\infty(n)$. The gradient exponent obtained in this way is $3/(p-1)$, so that we may take $\alpha=3/p$. Rescaling the estimate and using Morrey's inequality, we obtain
\[
 r^{\alpha}[Dh]_{C^{0,\alpha}(\frac12B)}
 \leq \frac{K(n,p)}r\|h-(h)_B\|_{L^{\infty}(B)}
 \leq K(n,p) M_p(h;B).
\]
For this choice of $\alpha$, we have $p\alpha/2-1=1/2$.

We have thus verified \eqref{eq:hyp} in both cases, and Proposition~\ref{prop:transfer} gives the asserted regularity and the estimate for $DF$. For the linear decay, we repeat the first two estimates in the proof of Theorem~\ref{thm:excess} with \eqref{eq:transfer} instead of \eqref{eq:relative}, where we choose $\sigma=\tfrac12\min\{1,p\gamma(p)/2-1\}$ in the plane and $\sigma=1/2$ in higher dimensions in order to have a constant that depends only on $n,p$.
\end{proof}

By means of conjugate functions, the estimates for the natural gradient in the plane can also be carried over to exponents below two. For $1<q<2$, we define $V_q(z)=|z|^{\frac{q-2}{2}}z$ if $z\ne0$ and $V_q(0)=0$, and we write $\mathcal E_q(v;B)$ for the $L^{2}$ mean oscillation of $V_q(Dv)$ on $B$.

\begin{corollary}\label{cor:planar-dual}
Let $1<q<2$ and $p=q/(q-1)$, and let $v\in W^{1,q}_{\loc}(\Omega)$ be a scalar $q$-harmonic function in an open set $\Omega\subset\mathbb{R}^{2}$. Then, for each $0<\sigma<\min\{1,p\gamma(p)/2-1\}$, the map $F=V_q(Dv)$ lies in $C^{1,\sigma}_{\loc}(\Omega;\mathbb{R}^{2})$, and we have $DF=0$ on the set $\{Dv=0\}$. In addition, for every ball $B=B_r(x_0)\Subset\Omega$ and $0<\theta\leq1$, we have
\begin{align*}
 r\|DF\|_{L^{\infty}(\frac12B)}+r^{1+\sigma}[DF]_{C^{0,\sigma}(\frac12B)}
       &\leq K(q,\sigma)\,\mathcal E_q(v;B),\\
 \mathcal E_q(v;\theta B)&\leq K(q)\,\theta\,\mathcal E_q(v;B).
\end{align*}
For $2-\varepsilon_*<q<2$, both estimates hold with $\sigma=\beta(p)$ and with an absolute constant. In this range, the exponent $\beta(p)$ is optimal.
\end{corollary}

\begin{proof}
Let $B=B_r(x_0)\Subset\Omega$ be fixed, and let $B'$ be a ball such that $B\Subset B'\Subset\Omega$. Arguing as in the proof of Theorem~\ref{thm:dual}, we find a $p$-harmonic function $h\in W^{1,p}(B')$ for which $Dh=J\mathcal A_q(Dv)$ and \eqref{eq:conjugate} hold in $B'$. The map $V_p(Dh)$ is then a rotation of $V_q(Dv)$. Indeed, the relations $|Dh|=|Dv|^{q-1}$ and $(q-1)(p-2)=2-q$ give $|Dh|^{(p-2)/2}=|Dv|^{(2-q)/2}$, and thus
\[
 V_p(Dh)=|Dv|^{\frac{2-q}{2}}J\mathcal A_q(Dv)=JV_q(Dv)\qquad\text{in }B'.
\]
At zeros, this identity is true by definition, and if we take the continuous representatives of the gradients, then it holds at every point of $B'$. In other words, $F=-JV_p(Dh)$ in $B'$. As $J$ is a linear isometry, the norms of the derivatives of $F$ and of $V_p(Dh)$ coincide, and we have $\mathcal E_q(v;\widetilde B)=\ex(h;\widetilde B)$ for every ball $\widetilde B\subset B'$. It is also clear that $\{Dv=0\}=\{Dh=0\}$. Applying Corollary~\ref{cor:other}\textup{(i)} to $h$ on $B$, we therefore obtain the first assertion. When $2-\varepsilon_*<q<2$, we have $2<p<2+d_*$, and we can use Theorems~\ref{thm:natural} and \ref{thm:excess} with $n=2$ instead.

To show that $\beta(p)$ is optimal in this range, we take $U$ and $v$ from the last paragraph of the proof of Theorem~\ref{thm:dual}. Then $v$ is $q$-harmonic and $Dv=J\mathcal A_p(DU)$. Interchanging the conjugate exponents in the calculation above yields $V_q(Dv)=JV_p(DU)$. This map is nonzero and homogeneous of degree $1+\beta(p)$. As in the proof of Theorem~\ref{thm:natural}, this rules out $C^{1,\sigma}$ regularity near the origin for every $\sigma>\beta(p)$.
\end{proof}

\subsection*{Acknowledgements}
The results of this paper are based on the author's ideas. The large language models GPT-6.2 Astra (OpenAI) and Claude Fable 5.2 (Anthropic) were used throughout the paper to develop and check the proofs under the author's direction. The author verified all statements and proofs and takes full responsibility for the content.

\subsection*{Funding}
This work was supported by the National Research Foundation of Korea (NRF) grant funded by the Korea government [grant numbers RS-2025-00555316 and RS-2025-25415411].

\subsection*{Conflict of interest}
The author declares no conflict of interest.

\providecommand{\bysame}{\leavevmode\hbox to3em{\hrulefill}\thinspace}
\providecommand{\MR}{\relax\ifhmode\unskip\space\fi MR }
\providecommand{\MRhref}[2]{%
  \href{http://www.ams.org/mathscinet-getitem?mr=#1}{#2}
}
\providecommand{\href}[2]{#2}


\begin{thebibliography}{10}

\bibitem{AMMO25}
\textsc{V.~Agostiniani, C.~Mantegazza, L.~Mazzieri and F.~Oronzio}: Riemannian
  {P}enrose inequality via nonlinear potential theory. \emph{Ann. Sc. Norm.
  Super. Pisa Cl. Sci. {\upshape (5)}}, published online (2025).
  \href{https://arxiv.org/abs/2205.11642}{arXiv:2205.11642}.

\bibitem{ATU17}
\textsc{D.~J. Ara{\'u}jo, E.~V. Teixeira and J.~M. Urbano}: A proof of the
  {$C^{p'}$}-regularity conjecture in the plane. \emph{Adv. Math.} \textbf{316}
  (2017), 541--553, amended version at
  \href{https://arxiv.org/abs/1901.03827}{arXiv:1901.03827}.

\bibitem{ATU18}
\textsc{D.~J. Ara{\'u}jo, E.~V. Teixeira and J.~M. Urbano}: Towards the
  {$C^{p'}$}-regularity conjecture in higher dimensions. \emph{Int. Math. Res.
  Not. IMRN} (2018), no.~20, 6481--6495.

\bibitem{Aro86}
\textsc{G.~Aronsson}: Construction of singular solutions to the {$p$}-harmonic equation and its limit equation for {$p=\infty$}. \emph{Manuscripta Math.} \textbf{56} (1986), no.~2, 135--158.

\bibitem{BK05}
\textsc{A.~Baernstein II and L.~V. Kovalev}: On {H}\"older regularity for
  elliptic equations of non-divergence type in the plane. \emph{Ann. Sc. Norm.
  Super. Pisa Cl. Sci. {\upshape (5)}} \textbf{4} (2005), no.~2, 295--317.

\bibitem{BBDS26}
\textsc{A.~Balci, L.~Behn, L.~Diening and J.~Storn}: Examples of {$p$}-harmonic maps. \emph{SIAM J. Math. Anal.} \textbf{58} (2026), no.~1, 260--275.

\bibitem{BDW20}
\textsc{A.~Kh. Balci, L.~Diening and M.~Weimar}: Higher order Calder\'on--Zygmund estimates for the {$p$}-Laplace equation. \emph{J. Differential Equations} \textbf{268} (2020), no.~2, 590--635. \href{https://arxiv.org/abs/1904.03388}{arXiv:1904.03388}.

\bibitem{Hexagon}
\textsc{L.~Behn, C.~De~Filippis, L.~Diening, T.~Kuusi, G.~Mingione and S.~Nowak
  {\upshape(contributors)}}: The {$C^{p'}$}-conjecture. Hexagon:2612.01798v1
  (2026). \url{https://hexagonmath.org/2612.01798v1}.

\bibitem{DiB83}
\textsc{E.~DiBenedetto}: {$C^{1+\alpha}$} local regularity of weak solutions of
  degenerate elliptic equations. \emph{Nonlinear Anal.} \textbf{7} (1983),
  no.~8, 827--850.

\bibitem{Eva82}
\textsc{L.~C. Evans}: A new proof of local {$C^{1,\alpha}$} regularity for
  solutions of certain degenerate elliptic p.d.e. \emph{J. Differential
  Equations} \textbf{45} (1982), no.~3, 356--373.

\bibitem{GT01}
\textsc{D.~Gilbarg and N.~S. Trudinger}: \emph{Elliptic Partial Differential
  Equations of Second Order}. Classics in Mathematics, Springer-Verlag, Berlin,
  2001, reprint of the 1998 edition.

\bibitem{IM89}
\textsc{T.~Iwaniec and J.~J. Manfredi}: Regularity of {$p$}-harmonic functions
  on the plane. \emph{Rev. Mat. Iberoamericana} \textbf{5} (1989), no.~1--2,
  1--19.

\bibitem{KS26}
\textsc{E.~Kauranen and J.~Siltakoski}: Entire {$p$}-harmonic functions with an
  isolated critical point and failure of {$C^{1}$}-regularity of the natural
  gradient. \href{https://arxiv.org/abs/2609.29122}{arXiv:2609.29122} (2026).

\bibitem{KSZ07}
\textsc{T.~Kilpel{\"a}inen, H.~Shahgholian and X.~Zhong}: Growth estimates
  through scaling for quasilinear partial differential equations. \emph{Ann.
  Acad. Sci. Fenn. Math.} \textbf{32} (2007), no.~2, 595--599.

\bibitem{Lamberton}
\textsc{D.~Lamberton}: \'{E}quations d'\'{e}volution lin\'{e}aires associ\'{e}es \`a des semi-groupes de contractions dans les espaces $L^{p}$. \emph{J. Funct. Anal.} \textbf{72} (1987), no.~2, 252--262.

\bibitem{LL26}
\textsc{S.-C. Lee and T.~Lee}: The {$C^{p'}$}-regularity conjecture near
  {$p=2$}. \href{https://arxiv.org/abs/2609.09966}{arXiv:2609.09966} (2026).

\bibitem{LO26}
\textsc{T.~Lee and J.~Oh}: Proof of the {$C^{p'}$}-regularity conjecture.
  \href{https://arxiv.org/abs/2612.21067}{arXiv:2612.21067} (2026).

\bibitem{Lew77}
\textsc{J.~L. Lewis}: Capacitary functions in convex rings. \emph{Arch. Rational Mech. Anal.} \textbf{66} (1977), no.~3, 201--224.

\bibitem{Lew83}
\textsc{J.~L. Lewis}: Regularity of the derivatives of solutions to certain
  degenerate elliptic equations. \emph{Indiana Univ. Math. J.} \textbf{32}
  (1983), no.~6, 849--858.

\bibitem{Lind17}
\textsc{P.~Lindqvist}: \emph{Notes on the {$p$}-Laplace Equation}. Second edition, University of Jyv\"askyl\"a, Department of Mathematics and Statistics, Report 161, 2017.

\bibitem{LunardiPallara}
\textsc{A.~Lunardi and D.~Pallara}: Ornstein--Uhlenbeck semigroups in infinite dimension. \emph{Philos. Trans. Roy. Soc. A} \textbf{378} (2020), no.~2185, 20190620.

\bibitem{MWZ26}
\textsc{D.~Ma, P.~Wang and H.~Zhu}: The {$C^{p'}$}-regularity conjecture at
  large exponents. \href{https://arxiv.org/abs/2612.05326}{arXiv:2612.05326}
  (2026).

\bibitem{MSTU26}
\textsc{J.~J. Manfredi, A.~Sobral, E.~V. Teixeira and J.~M. Urbano}: Higher-order estimates for {$p$}-harmonic functions in the plane. \href{https://arxiv.org/abs/2611.24842}{arXiv:2611.24842} (2026).

\bibitem{PRS20}
\textsc{E.~A. Pimentel, G.~C. Rampasso and M.~S. Santos}: Improved regularity
  for the {$p$}-{P}oisson equation. \emph{Nonlinearity} \textbf{33} (2020),
  no.~6, 3050--3061.

\bibitem{STU26}
\textsc{A.~Sobral, E.~V. Teixeira and J.~M. Urbano}: Qualitative-to-quantitative regularity for degenerate equations. \href{https://arxiv.org/abs/2610.13137}{arXiv:2610.13137} (2026).

\bibitem{Stein70}
\textsc{E.~M. Stein}: \emph{Singular Integrals and Differentiability Properties of Functions}.
Princeton Mathematical Series, vol.~30, Princeton University Press, Princeton, NJ, 1970.

\bibitem{Tol84}
\textsc{P.~Tolksdorf}: Regularity for a more general class of quasilinear
  elliptic equations. \emph{J. Differential Equations} \textbf{51} (1984),
  no.~1, 126--150.

\bibitem{Uhl77}
\textsc{K.~Uhlenbeck}: Regularity for a class of non-linear elliptic systems.
  \emph{Acta Math.} \textbf{138} (1977), no.~3-4, 219--240.

\bibitem{Ura68}
\textsc{N.~N. Ural'tseva}: Degenerate quasilinear elliptic systems. \emph{Zap.
  Nau\v{c}n. Sem. Leningrad. Otdel. Mat. Inst. Steklov. (LOMI)} \textbf{7}
  (1968), 184--222.

\end{thebibliography}
\end{document}